\documentclass[a4paper,11pt]{article}
\usepackage{amssymb,amsmath,amsthm,amsfonts}
\usepackage{bookmark}
\usepackage{mathrsfs}
\usepackage{multirow}
\usepackage{graphicx}
\usepackage{authblk}
\usepackage{indentfirst}
\usepackage{multicol}
\usepackage{tabu}
\usepackage{url}
\usepackage{fancyhdr}
\usepackage[numbers]{natbib}
\usepackage[all]{xy}
\usepackage{mathtools}
\usepackage[english]{babel}
\usepackage{colortbl}
\usepackage{caption}
\usepackage{hyperref}\usepackage{subcaption}
\usepackage{float}\usepackage{enumitem}\usepackage{xcolor}\usepackage{tikz-cd}\usepackage{bm}
\usepackage{tikz}
\usetikzlibrary{arrows.meta, positioning}

\definecolor{utInk}{HTML}{17354C}
\definecolor{utBlue}{HTML}{C00087}
\definecolor{utAccent}{HTML}{A34316}
\definecolor{utInternal}{HTML}{1659D4}
\tikzset{
  ut diagram/.style={x=1pt,y=1pt,line cap=round,line join=round,
    draw=utInk,line width=1.12pt,every node/.style={font=\normalsize,text=black,inner sep=1.5pt}},
  ut over/.style={preaction={draw=white,line width=4.6pt,line cap=butt}},
  ut flow/.style={-{Stealth[length=4.6pt,width=4.2pt]},line width=1pt},
  ut guide/.style={line width=.55pt,draw=black!70}
}
\newcommand{\UTpaircross}{%
  \foreach \i/\tone in {0/utBlue,1/utInk}{
    \draw[\tone] ({20+20*\i},0) .. controls +(0,19) and +(0,-19) .. ({-20+20*\i},66);
  }
  \foreach \i/\tone in {0/utBlue,1/utInk}{
    \draw[\tone,ut over] ({-20+20*\i},0) .. controls +(0,19) and +(0,-19) .. ({20+20*\i},66);
  }
  \foreach \x/\tone in {-20/utBlue,0/utInk,20/utBlue,40/utInk}{
    \draw[ut flow,\tone] (\x,-6) -- (\x,0);
  }
}
\newcommand{\UTcable}[1]{%
  \foreach \sector in {30,150,270}{
    \begin{scope}[rotate=\sector]
      \foreach \t/\tone in {-3.8/utInk,3.8/utBlue}{
        \ifnum#1=1\def\tone{utInk}\fi
        \draw[\tone]
          ({8.66025+.5*(45+\t)},{5-.866025*(45+\t)})
          .. controls +(8,9.2) and +(16,-12) ..
          ({25+.6*\t},{.8*\t})
          .. controls +(-5.6,4.2) and +({.866025*(6+.2*\t)},{-.5*(6+.2*\t)}) ..
          ({.5*(14+\t)},{.866025*(14+\t)});
      }
      \foreach \t/\tone in {-3.8/utInk,3.8/utBlue}{
        \ifnum#1=1\def\tone{utInk}\fi
        \draw[\tone,ut over] ({.5*(14+\t)},{-.866025*(14+\t)})
          .. controls +({.866025*(6+.2*\t)},{.5*(6+.2*\t)}) and +(-5.6,-4.2) ..
          ({25+.6*\t},{-.8*\t})
          .. controls +(16,12) and +(8,-9.2) ..
          ({8.66025+.5*(45+\t)},{-5+.866025*(45+\t)});
      }
    \end{scope}
  }
  \foreach \sector in {0,120,240}{
    \begin{scope}[rotate=\sector]
      \ifnum\numexpr#1+\sector\relax=1
        \draw[utAccent] (-10,48.8) .. controls +(7,2.4) and +(-7,2.4) .. (10,41.2);
        \draw[utAccent,ut over] (-10,41.2) .. controls +(7,2.4) and +(-7,2.4) .. (10,48.8);
      \else
        \foreach \t/\tone in {-3.8/utInk,3.8/utBlue}{
          \ifnum#1=1\def\tone{utInk}\fi
          \draw[\tone] (-10,{45+\t}) .. controls +(6.5,2.25) and +(-6.5,2.25) .. (10,{45+\t});
          \ifnum\sector=240
            \draw[ut flow,\tone] (-3,{46.57+\t}) -- (2,{46.62+\t});
          \fi
        }
      \fi
    \end{scope}
  }
}

\newtheorem{theorem}{Theorem}[section]
\newtheorem{corollary}[theorem]{Corollary}

\newtheorem{lemma}[theorem]{Lemma}
\newtheorem{proposition}[theorem]{Proposition}

\theoremstyle{definition}

\newtheorem{remark}[theorem]{Remark}

\newcommand{\Kh}{\operatorname{Kh}}
\newcommand{\HH}{\operatorname{HH}}
\newcommand{\red}{\widetilde{\Kh}}
\newcommand{\ZZ}{\mathbb Z}
\newcommand{\QQ}{\mathbb Q}
\newcommand{\id}{\operatorname{id}}

\newcommand{\coker}{\operatorname{coker}}
\newcommand{\im}{\operatorname{im}}

\bookmarksetup{depth=2}
\title{Unbounded $2$-primary torsion exponents in the Khovanov homology of knots}

\author[1]{Jian Liu}
\author[1]{Kefeng Liu}%
\affil[1]{Mathematical Science Research Center, Chongqing University of Technology, Chongqing 400054, China}

\makeatletter
    \renewcommand*{\@fnsymbol}[1]{\ensuremath{\ifcase#1\or \dagger\or *\or *\or
   \mathsection\or \else\@ctrerr\fi}}
\makeatother
\date{}

\begin{document}
\maketitle

\paragraph{Abstract}
Let $B_s$ be the closure of the four-strand braid $(\sigma_2\sigma_1\sigma_3\sigma_2)^{2s+1}\sigma_1^{-1}$. For every $1\le r\le s$, both $\Kh(B_s;\ZZ)$ and $\red(B_s;\ZZ)$ contain $(\ZZ/2^r)^2$ as a direct summand. Hence the two-primary torsion exponent is unbounded among knots of braid index four. For $s\ge r+3$, a Hochschild trace identifies $\Kh^{8s-2r,20s-1-4r}(B_s;\ZZ)$ with the cokernel of a map sending a generator of $\ZZ$ to $2^r$ times a primitive class. Two full-twist maps extend the summand calculation to $r=s$. A computation for $T(4,4s+2)$ then gives $\Kh^{6s,16s-1}(B_s;\ZZ)\cong\ZZ/2^s$. For the flat two-cables of $T(2,2s+1)$, we prove both assertions of Conjecture~3.14 of Mukherjee, Przytycki, Silvero, Wang and Yang.

\paragraph{Keywords}
{\small Khovanov homology, $2$-primary torsion, braid index, Hochschild homology, torus links.\par}


\tableofcontents

\section{Introduction}
Write $\Kh^{i,j}$ and $\red^{i,j}$ for ordinary and reduced even Khovanov homology \cite{Kho}, with cohomological degree $i$ and quantum degree $j$. We use integral coefficients unless otherwise specified and place the reduced unknot in bidegree $(0,0)$. For a knot $K\subset S^3$, define $e_2(K)=\min\{e\ge0:2^e\Kh(K;\ZZ)[2^\infty]=0\}$, where $[2^\infty]$ denotes the two-primary torsion subgroup.

Sch\"utz \cite[Theorem~1.2]{Sch} proved $e_2(K)\le1$ for closed three-braids. For four-braids, Mukherjee, Przytycki, Silvero, Wang and Yang \cite[\S3.4]{MPS} computed summands of order $2^{23}$ and conjectured two families of summands in flat two-cables of torus knots. For $p\in\{3,5,7\}$, Mukherjee and Sch\"utz \cite{MS} constructed links with cyclic summands of arbitrarily large $p$-power order.

\subsection{Main results}
\begin{figure}[htbp]
\centering
\begin{tikzpicture}[ut diagram,scale=0.8]
  \begin{scope}[shift={(0,-25)}]
    \UTpaircross
    \foreach \x/\i in {-20/1,0/2,20/3,40/4}{
      \node at (\x,-14) {$\i$};
    }
  \end{scope}
  \begin{scope}[shift={(148,0)}]
    \UTcable{0}
  \end{scope}
  \begin{scope}[shift={(290,0)}]
    \UTcable{1}
    \node[anchor=west] at (32,60) {$\sigma_1^{-1}$};
    \draw[line width=.5pt] (32,60) -- (13,60) -- (1,51);
  \end{scope}
  \node[anchor=base] at (10,-65) {(a) $P$};
  \node[anchor=base] at (148,-65) {(b) $F_1=\widehat{P^3}$};
  \node[anchor=base] at (290,-65) {(c) $B_1=\widehat{P^3\sigma_1^{-1}}$};
\end{tikzpicture}
\caption[The four-braid $P$ and the closures $F_1$ and $B_1$.]{Read $P$ from bottom to top, with the rightmost factor acting first. Closing three copies gives the flat two-cable $F_1$ of the trefoil. In (c) we have moved $\sigma_1^{-1}$ cyclically to the top of the closed braid. This crossing joins the two components of $F_1$ to form $B_1$.}
\label{fig:knot-family}
\end{figure}
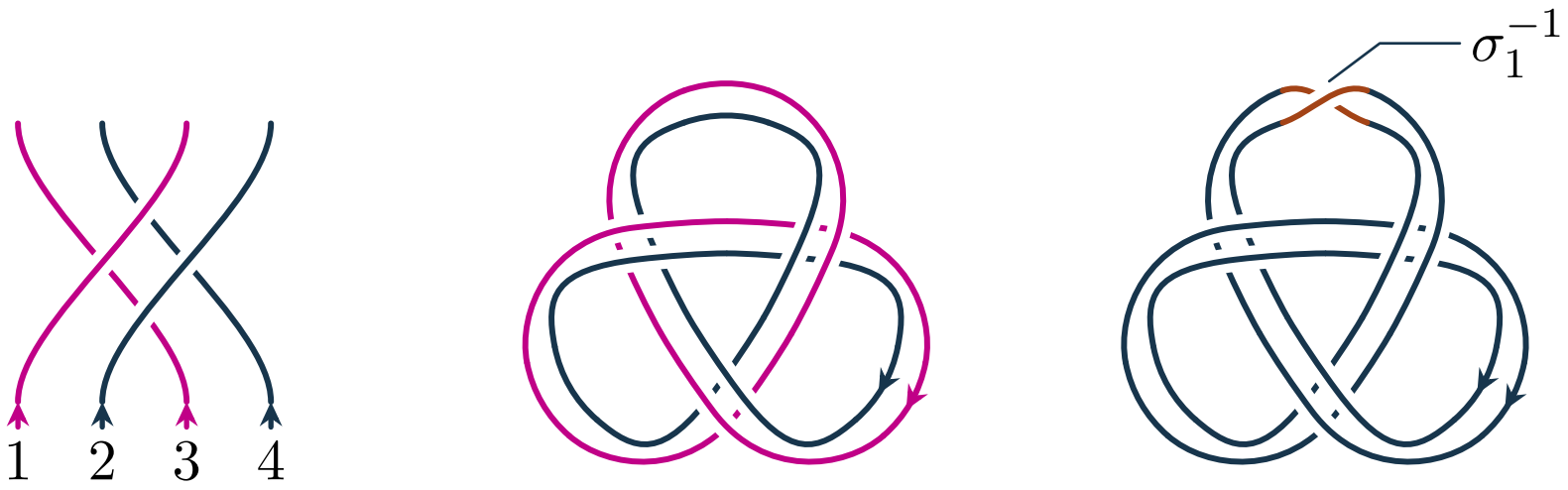

We prove that $\sup_K e_2(K)=\infty$ using the four-braids of \cite[\S3.4]{MPS}. Set
\[
 P=\sigma_2\sigma_1\sigma_3\sigma_2,\quad
 B_s=\widehat{P^{2s+1}\sigma_1^{-1}},\quad s\ge1.
\]
The permutations $(13)(24)$ of $P$ and $(12)$ of $\sigma_1^{-1}$ compose to a four-cycle. Thus $B_s$ is a knot with an $(8s+5)$-crossing diagram. Figure~\ref{fig:knot-family} shows the construction for $s=1$.

For the statements below, write
\[
 h=8s-2r,\quad q=20s-4r,\quad
 T_2=\ZZ/2,\quad T_3=\ZZ/2\oplus\ZZ/4,\quad
 T_m=(\ZZ/2)^2\oplus\ZZ/4,\quad m\ge4.
\]

\begin{theorem}\label{th:stable}
For $r\ge1$, we have
\begin{alignat}{2}
 \Kh^{h,q-1}(B_s)&\cong\ZZ\oplus(\ZZ/2)^2\oplus\ZZ/2^r,
     &\quad& s\ge r+3,\label{eq:lower-stable}\\
 \Kh^{h+1,q+3}(B_s)&\cong\ZZ^2\oplus T_{r+1}\oplus\ZZ/2^r,
     &\quad& s\ge r+2.\label{eq:upper-stable}
\end{alignat}
In particular, $e_2(B_s)$ is unbounded on knots of braid index four.
\end{theorem}

\begin{theorem}\label{th:all}
For every $1\le r\le s$, each of the groups
\[
 \Kh^{8s-2r,20s-1-4r}(B_s),\quad
 \red^{8s-2r,20s-4r}(B_s)
\]
contains $\ZZ/2^r$ as a direct summand. For $r=s$, the marked inclusion identifies the two groups, each cyclic of order $2^s$.
\end{theorem}

Thus we have $e_2(B_s)\ge s$, with no upper bound asserted for the other bidegrees. For instance, we have $\Kh^{384,1023}(B_{64})\cong\ZZ/2^{64}$. For every $1\le r\le s$, Theorem~\ref{th:all-odd} and Corollary~\ref{cor:all-red-odd} give a second summand $\ZZ/2^r$ in $\Kh^{h+1,q+3}(B_s)$ and $\red^{h+3,q+6}(B_s)$, respectively. Corollary~\ref{cor:flat} proves \cite[Conjecture~3.14]{MPS} for flat two-cables.

\subsection{Outline of the proof}
Cut the braid between the positive half-twists and the negative two-strand twist. Evaluation on the sum $F$ of the two planar cups gives bimodules over $H=\operatorname{End}(F)^{\mathrm{op}}$. We use the derived colimit model~\cite{LLS} to compute the cofiber of trace evaluation on the cube of negative crossings. For $d$ positive half-twists, this cofiber vanishes in degrees above $3d$, so trace evaluation induces an isomorphism for $h>3d+1$ (Proposition~\ref{pr:finite-trace}). For stable braid constructions, see \cite{Roz}.

The half-turn interchanges the signed dot variables in the corner $B=e_UHe_U$ for $U=(12)(34)$. Write $\tau$ for the induced automorphism of $H$. Proposition~\ref{pr:trace-corner} identifies the group in \eqref{eq:lower-stable} with the cokernel of the map induced by $B\hookrightarrow H$,
\[
 \HH_{2m}(B,B_\tau)_{4m+2}
   \longrightarrow\HH_{2m}(H,H_\tau)_{4m+2},\quad m=r+2.
\]
The source is infinite cyclic. In the expansion of \eqref{eq:corner-image}, the relation $xc^3=0$ between the dot $x$ and the sum $c$ of the two saddles forces every surviving coefficient to be divisible by $2^{m-2}$. Thus a generator maps to $2^{m-2}w_m$. An integral functional $\lambda$ on the target satisfies $\lambda(w_m)=-1$, so $\ZZ w_m$ splits off and the cokernel contains $\ZZ/2^{m-2}=\ZZ/2^r$ as a direct summand.

Section~\ref{sec:trace-model} develops the Hochschild trace model. In Section~\ref{sec:corner-index}, we prove Theorem~\ref{th:stable}. Sections~\ref{sec:beyond} and~\ref{sec:kel} treat the cases beyond the stable range and complete the proof of Theorem~\ref{th:all}. Section~\ref{sec:applications} gives applications.

\section{Hochschild traces of braid closures}
\label{sec:trace-model}

Let $\Delta$ denote the positive four-strand half-twist. Writing $i$ for $\sigma_i$ in braid words, set
\[
 P=2132,\quad \Delta=132132,\quad
 L_{d,p}=\widehat{\Delta^d \sigma_1^{-p}},
 \quad d>0,\ p\ge 0.
\]
Orient all strands in the braid direction. The braid relations give $\Delta=P\sigma_1\sigma_3$, $P\sigma_1=\sigma_3P$, $P\sigma_3=\sigma_1P$ and $(321)^2=P\sigma_1^2=\sigma_1^{-1}\Delta\sigma_1$. Taking closures, we obtain
\[
 L_{2s+1,0}=T(4,4s+2),\quad
 L_{2s+1,4s+3}=\widehat{P^{2s+1}\sigma_1^{-1}}=B_s .
\]
Indeed, we have $\Delta^{2s+1}=P^{2s+1}(\sigma_1\sigma_3)^{2s+1}$. In the closure, moving $\sigma_3^{2s+1}$ past $P^{2s+1}$ converts it to $\sigma_1^{2s+1}$, leaving exponent $2(2s+1)-(4s+3)=-1$ on $\sigma_1$.

Write $C(D)$ for the normalized Bar--Natan complex of a diagram $D$ with $c$ crossings, $c_-$ of them negative. A state with $k$ one-resolutions has cohomological degree $k-c_-$ and quantum shift $\{k+c-3c_-\}$, where $\{b\}$ raises quantum degree by $b$. We use the additive dotted cobordism category and Khovanov's arc algebra \cite{BN,Arc}. The local relations are neck-cutting, $X^2=0$ and the evaluations $0,1$ of undotted and once-dotted spheres, respectively. The circle labels $1,X$ have degrees $1,-1$. In a stack, the rightmost factor acts first.

\subsection{Derived colimits and the Hochschild trace}\label{sec:trace-map}
The two planar cups are $U=(12)(34)$ and $V=(14)(23)$. Set $F=U\oplus V$ and $H=\operatorname{End}(F)^{\mathrm{op}}$. We multiply cobordisms in order of application, so $e_iHe_j=\operatorname{Hom}(i,j)$ for $i,j\in\{U,V\}$, with $e=e_U$, $f=e_V$ the identity idempotents. Hom spaces include all quantum degrees. Bending the source into the reflected cap $i^*$ gives
\[
 \operatorname{Hom}(i,j)\cong
 \mathcal F(i^*j)\{-2\},
\]
where $\mathcal F$ is the Frobenius evaluation and the two bent arcs account for the shift $\{-2\}$. Neck-cutting reduces fillings to disks with at most one dot each. Complementary disk labels pair dually with these fillings. The degrees of an identity, a saddle and a dot are $0,-1,-2$, respectively.

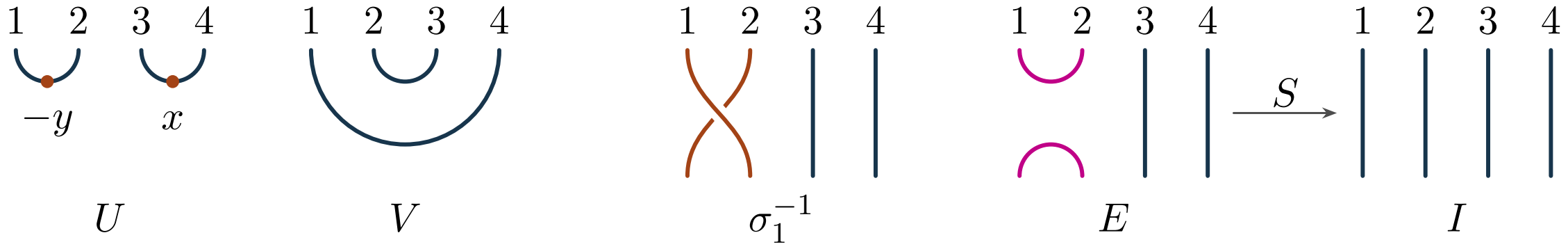
\begin{figure}[htbp]
\centering
\begin{tikzpicture}[ut diagram]
  \foreach \x/\lab in {0/{-y},34/x}{
    \draw (\x,34) arc[start angle=180,end angle=360,radius=8.5];
    \fill[utAccent] ({\x+8.5},25.5) circle (1.75pt);
    \node at ({\x+8.5},15) {$\lab$};
  }
  \begin{scope}[shift={(80,0)}]
    \draw (0,34) arc[start angle=180,end angle=360,radius=25.5];
    \draw (17,34) arc[start angle=180,end angle=360,radius=8.5];
  \end{scope}
  \foreach \offset in {0,80,182,272,365}{
    \foreach \i in {1,2,3,4}{
      \node at ({\offset+17*(\i-1)},42) {$\i$};
    }
  }
  \foreach \offset in {182,272,365}{
    \begin{scope}[shift={(\offset,0)}]
      \draw (34,0) -- (34,34) (51,0) -- (51,34);
    \end{scope}
  }
  \draw[utAccent] (182,0) .. controls +(0,15) and +(0,-15) .. (199,34);
  \draw[utAccent,ut over] (199,0) .. controls +(0,15) and +(0,-15) .. (182,34);
  \draw[utBlue] (272,34) arc[start angle=180,end angle=360,radius=8.5]
                (272,0) arc[start angle=180,end angle=0,radius=8.5];
  \draw[ut guide,-{Stealth[length=4pt]}] (330,17) -- node[above] {$S$} (358,17);
  \draw (365,0) -- (365,34) (382,0) -- (382,34);
  \node[anchor=base] at (25.5,-15) {$U$};
  \node[anchor=base] at (105.5,-15) {$V$};
  \node[anchor=base] at (207.5,-15) {$\sigma_1^{-1}$};
  \node[anchor=base] at (297.5,-15) {$E$};
  \node[anchor=base] at (390.5,-15) {$I$};
\end{tikzpicture}
\caption{The cup matchings $U,V$ and the two resolutions of the negative crossing. The labels on $U$ give the individual dot operators. With inputs at the bottom, the saddle $S$ takes the $0$-resolution $E$ to the $1$-resolution $I$.}
\label{fig:cups-saddle}
\end{figure}

The internal grading on $H$ is the negative of the Hom grading. Let $x$ be the dot at position four on both cups, $a\in fHe$ and $b\in eHf$ the undotted saddles, and $c=a+b$. Then we have
\begin{equation}\label{eq:arc-relations}
 x^2=0,\quad xc=cx,\quad c^3=2xc.
\end{equation}
Neck-cutting identifies $c^2$ at either cup with the sum of its dots, which act equally on a saddle. Together with the vertex idempotents and arrow endpoints, \eqref{eq:arc-relations} presents $H$. At each initial vertex, the relations reduce all paths to the span of $1,c,c^2,x,xc,xc^2$, a unimodular change of the disk basis. Setting $y=e(x-c^2)e$ gives
\[
 A=\ZZ[x]/(x^2),\quad B=eHe=\ZZ[x,y]/(x^2,y^2).
\]
In $B$, the unit is $e$, $x$ is the dot on $(34)$ and $y$ is minus the dot on $(12)$. Figure~\ref{fig:cups-saddle} shows the two matchings and the signs of the dots on $U$.

For a four-to-four crossingless tangle $W$, let
\[
 M(W)=\operatorname{Hom}(F,WF),\quad
 e_iM(W)e_j=\operatorname{Hom}(i,Wj).
\]
The left action is precomposition and the right action is postcomposition inside $W$. Extend $M$ and $\mathcal K(W)=\mathcal F(\widehat W)$ termwise to bounded tangle complexes. For $H^e=H\otimes_\ZZ H^{\mathrm{op}}$, regard an $H$-bimodule $N$ as a right $H^e$-module via $n\cdot(a\otimes b^{\mathrm{op}})=bna$. Write $\operatorname{Tr}_H(N)=N\otimes^{\mathbf L}_{H^e}H$.

For $m\colon i\to Wi$, closure joins the two copies of $i$. The two saddles have total degree $-2$, so closure from $\mathcal F(i^*Wi)\{-2\}$ preserves quantum degree. We send off-diagonal blocks to zero. Since $ma$ and $am$ have the same closure for $m\in M(W)$ and $a\in H$, closure factors through $M(W)/[H,M(W)]$. Composing with the augmentation from derived to ordinary tensor product gives the natural evaluation
\begin{equation}\label{eq:trace-eval}
 \epsilon_W\colon\mathcal T(W):=\operatorname{Tr}_H(M(W))
 \longrightarrow M(W)\otimes_{H^e}H
 \longrightarrow\mathcal K(W).
\end{equation}
Since $H$ is free over $\ZZ$, its bar resolution computes $\mathcal T(W)$ by $C_\ell(H,M)=M\otimes_\ZZ H^{\otimes\ell}$ with differential $b+(-1)^\ell d_M$. Length $\ell$ contributes cohomological degree $-\ell$. In the alternating sum $b$, the first and last faces are the right and left actions, and interior faces multiply adjacent factors. Internal degrees contribute no signs. In this model, $\epsilon_W$ is closure in length zero and vanishes in positive lengths.

Set $\mathcal E(W)=\operatorname{cofib}(\epsilon_W)$. We take cofibers functorially on complexes, using a fixed projective resolution of $H$ over $H^e$. Closure commutes with cobordisms. Hence $\epsilon$ is natural in $W$, and $\mathcal E$ is exact on the bounded homotopy category since $\mathcal T$ and $\mathcal K$ preserve homotopies and cones.

Let $W_\bullet$ be the cube obtained by resolving $c$ ordered crossings, of which $c_-$ are negative. The unresolved part may be a bounded tangle complex. Include the shift $\{|v|+c-3c_-\}$ in $W_v$ and use unsigned saddle maps. Write $W$ for the signed total complex, with $W_v$ in cube degree $|v|-c_-$. Set $Q=\{0,1\}^c$ and $Q^\circ=Q\setminus\{\mathbf 1\}$. We use the total homotopy cofiber of \cite[Definition~3.4]{LLS} with the normalization
\[
 \mathcal C_Q(Z)=\operatorname{cofib}\!\left(
 \mathbf L\operatorname*{colim}_{v\in Q^\circ}Z_v\longrightarrow Z_{\mathbf 1}
 \right)[c-c_-],\quad (A[k])^h=A^{h-k}.
\]

\begin{lemma}\label{lem:trace-cube}
For $X_v=M(W_v)$, we have natural equivalences
\[
 \mathcal T(W)\simeq\operatorname{Tr}_H\bigl(\mathcal C_Q(X)\bigr)
 \simeq\mathcal C_Q\bigl(\operatorname{Tr}_H X\bigr),
 \quad \mathcal K(W)\simeq\mathcal C_Q\bigl(\mathcal K(W_\bullet)\bigr).
\]
Under these identifications, $\epsilon_W$ is induced by the vertex evaluations. In particular, we have
\[
 \mathcal E(W)\simeq\mathcal C_Q\bigl(\mathcal E(W_\bullet)\bigr).
\]
\end{lemma}
\begin{proof}
We use the iterated cone argument of \cite[Lemma~3.13]{LLS} in complexes of graded $H$-bimodules. For $c=0$ the total homotopy cofiber is the sole vertex. For $c>0$, splitting the cube along its last coordinate expresses the unshifted total homotopy cofiber as the cone of the map between the total homotopy cofibers of the two faces. Induction gives the signed total complex, also for bounded complexes at the vertices. After the shift, the cube degree of $X_v$ is $-(c-|v|)+c-c_-=|v|-c_-$. The saddle maps commute with both cup actions, so this identifies $M(W)$ with $\mathcal C_Q(X)$ as a bimodule complex. The same argument applies after closure.

Derived tensor product preserves homotopy colimits, hence commutes with $\mathcal C_Q$. Interchanging cube degree $|v|-c_-$ and Hochschild length $\ell$ introduces the sign $(-1)^{(|v|-c_-)\ell}$. This sign is $1$ in length zero, the only length on which closure is nonzero. Thus $\epsilon_W$ identifies with $\mathcal C_Q(\epsilon_{W_\bullet})$. Taking cofibers gives the last equivalence since homotopy colimits commute with one another.
\end{proof}

For a $\ZZ$-free algebra $R$, an $(H,R)$-bimodule $Y$ and an $(R,H)$-bimodule $Z$, we have the cyclicity isomorphism
\[
 \operatorname{Tr}_H(Y\otimes_R^{\mathbf L}Z)
 \simeq\operatorname{Tr}_R(Z\otimes_H^{\mathbf L}Y).
\]
Indeed, take projective bimodule resolutions of $Y$ and $Z$. Their tensor product over $R$ is termwise projective over $H^e$ since $R$ is $\ZZ$-free, and similarly with $R$ and $H$ interchanged. Cyclic permutation with the Koszul sign identifies the two ordinary commutator quotients of these tensor products.

\begin{lemma}\label{lem:trace-zero}
If $W$ is a crossingless tangle with no through strands, then $\epsilon_W$ is a quasi-isomorphism. Thus $\mathcal E$ vanishes on every bounded complex of such tangles.
\end{lemma}
\begin{proof}
After delooping disjoint circles, it suffices to take $W=ij^*$. Bending gives $M(W)\cong He_i\otimes_\ZZ e_jH\{2\}$. By cyclicity with $R=\ZZ$ and projectivity of $e_jH$, we obtain
\[
 \mathcal T(W)\simeq e_jH\otimes_H^{\mathbf L}He_i\{2\}
 \cong e_jHe_i\{2\}\cong\mathcal F(j^*i).
\]
The identification sends $[u\otimes v]$ to $vu$, the composite obtained by closure. The last assertion follows by exactness, since a bounded complex is obtained from its shifted terms by finitely many cones.
\end{proof}

\subsection{The stable range}

\begin{lemma}\label{lem:smallhalf}
The normalized braid complex of $\Delta$ is homotopy equivalent to a complex of through degree zero in cohomological degrees $\ge4$.
\end{lemma}
\begin{proof}
The braid relations give $132132=312132=321232=321323=\Delta$.

Read the indices of $132132$ at the ones of the smoothing word. A nonempty subsequence yields two through strands precisely when successive indices differ by at most one. Repeating an index creates a circle, changing it by one moves the turnback, and changing it by two joins the remaining through strands. Stacking cannot restore a through strand.

Every choice of at least five letters contains a consecutive pair $13$. A four-letter subsequence with two through strands must omit one letter from each pair $13$. The four targets and their degree-three sources are
\[
\begin{array}{c|c|c|c}
 \text{source}&\text{subsequence}&\text{target}&\text{subsequence}\\ \hline
 010011&332&011011&3232\\
 011001&322&011101&3212\\
 100101&112&101101&1212\\
 101001&122&101011&1232
\end{array}
\]
Deloop the unique circle in each source and retain its summand labelled $1$. Each listed edge merges this circle into an arc and restricts to the identity up to the cube sign. The label has degree one, so the quantum shifts agree. The one-bit rule permits off-diagonal entries only at $(1,2)$ and $(3,4)$ in the target-by-source matrix. Its diagonal entries are units, so Gaussian elimination cancels all four targets. All remaining terms in degrees $\ge4$ have through degree zero.
\end{proof}

\begin{proposition}\label{pr:finite-trace}
For $d>0$, $p\ge0$ and $W=C(\sigma_1^{-p}\Delta^d)$, we have $H^k(\mathcal E(W))=0$ for $k>3d$. Consequently, $\epsilon_W$ induces an isomorphism
\[
 H^{h,q}(\mathcal T(W))\cong\Kh^{h,q}(L_{d,p}),
 \quad h>3d+1.
\]
\end{proposition}
\begin{proof}
Resolve only the $p$ negative crossings. For $p=0$, the cube has one vertex. At each vertex $v$, let $V_v$ be the complex obtained from $W_v$ by replacing every copy of $C(\Delta)$ by the model of Lemma~\ref{lem:smallhalf}. In degree $i>3d$, at least one half-twist contributes degree $\ge4$. Stacking cannot increase the through degree, so every summand of $V_v^i$ has through degree zero.

The subcomplex $V_v^{>3d}$ and quotient $V_v^{\le3d}$ give the distinguished triangle
\[
 V_v^{>3d}\longrightarrow V_v\longrightarrow V_v^{\le3d}
 \longrightarrow V_v^{>3d}[-1].
\]
Since $W_v\simeq V_v$, Lemma~\ref{lem:trace-zero} and exactness give $\mathcal E(W_v)\simeq\mathcal E(V_v^{\le3d})$. Both $\mathcal K$ and $\mathcal T$ preserve the upper degree bound $3d$, since closure is termwise and the projective resolution of $H$ lies in nonpositive degrees. Hence $\mathcal E(W_v)\in D^{\le3d}(\ZZ)$ in every quantum degree.

Here $c=c_-=p$, so $\mathcal C_Q$ has no overall shift. Since $D^{\le3d}(\ZZ)$ is closed under finite homotopy colimits, Lemma~\ref{lem:trace-cube} gives $\mathcal E(W)\in D^{\le3d}(\ZZ)$. For $h>3d+1$, the groups $H^{h-1}(\mathcal E(W))$ and $H^h(\mathcal E(W))$ both vanish, giving the isomorphism.
\end{proof}

\subsection{The signed half-turn and the two-strand twist}\label{sec:two-strand}
Assume that $d$ is odd and set $N=4d$. Take cohomology first in the positive braid direction. Sliding $\Delta^d$ past a cup $j$ rotates its disk by $d$ half-turns, preserving each planar matching. With orientations induced by the cups, two strands point each way. Each pair crosses once per half-twist, giving four negative crossings per half-twist. Returning to the braid orientation adds $(4d,12d)$ to the bidegree. The normalized Reidemeister homotopies thus identify $\Delta^d j$ with $j\{3N\}$ in degree $N$.

Transporting a dot across a crossing negates its action up to homotopy. By neck-cutting, the graded commutator of the signed reverse saddle with the differential is the sum of the dot maps on the two sides. The remaining edges cancel in pairs by the cube signs. Reidemeister maps fixed near the outgoing boundary commute with its dot. Each strand crosses $3d$ times, so its dot acquires the sign $(-1)^{3d}=-1$. The half-turn exchanges the two dots of $U$ and preserves their positions on $V$.

The degree $-1$ Hom group between distinct cups is generated by the undotted saddle. Suppose transport multiplies $a,b$ by $\alpha_0,\beta_0$, respectively. By neck-cutting, the composite of the original saddles is the sum of the two dots on the cup. Transport negates this nonzero sum, so $\alpha_0\beta_0=-1$. Choosing the sign of one cup equivalence gives
\begin{equation}\label{eq:rotation}
 \tau(e)=e,\quad \tau(f)=f,\quad
 \tau(b)=b,\quad \tau(a)=-a,\quad
 \tau(ex)=y,\quad \tau(y)=ex,\quad \tau(fx)=-fx.
\end{equation}
The subscript $\tau$ twists the right action. For crossingless $W$, the braid cohomology of $M(W\Delta^d)$ vanishes outside degree $N$, where it equals
\begin{equation}\label{eq:half-turn-bimodule}
 M(W)_\tau\{3N\}.
\end{equation}
The cup equivalences act only on $\Delta^d$, so the identification is natural in $W$. The transported actions are needed only on cohomology.

We turn to the negative factor $\sigma_1^{-p}$. Let $E$ pair $1,2$ at both boundaries and carry straight strands at $3,4$. Write $I$ for the identity, $S:E\to I$ for the saddle in Figure~\ref{fig:cups-saddle}, and $X_L,X_R$ for dots on the output and input turnbacks, respectively. The normalized complex of $\sigma_1^{-p}$ shifted by $\{p\}$ has a model with $I$ in degree zero and
\[
 E_j=E\{1-2j\}\quad\text{in degree }-j,\quad 1\le j\le p.
\]
The arrow out of $E_1$ is $S$. The arrow out of $E_j$ for $j\ge2$ is $X_L+(-1)^{j-1}X_R$, up to signs on the terms.

For $p=1$, this is the crossing complex. For the induction step, we tensor on the right with that complex. Delooping the circle in $E_jE$ gives summands labelled $1,X$, mapping to $E_jI$ by $(1,X_R)$ up to the tensor sign. Identify the kernel by $v\mapsto(-X_Rv,v)$. Multiplication by $X$ on the circle and $X_R^2=0$ restrict the old arrow $X_L+\epsilon X_R$ to $X_L-\epsilon X_R$ on these kernels. At $j=1$, the saddle merges the circle into the output turnback, giving $X_L-X_R$. Thus the kernels, $IE$ and $II$ form a subcomplex with the required shifts, since the second coordinate has label $X$ of degree $-1$. In increasing order of $j$, cancel each complementary $1$-summand against $E_jI$. No arrow leaves the retained subcomplex, so these cancellations preserve its differential.

There is an isomorphism of graded bimodules
\begin{equation}\label{eq:turnback-bimodule}
 M(E)\cong He\otimes_A eH\{1\}.
\end{equation}
For $u:i\to U$ and $v:U\to j$, the map from right to left is the composite
\[
 i\xrightarrow{u} U\xrightarrow{\rho} EU\xrightarrow{Ev} Ej ,
\]
where $\rho$ creates a circle at $1,2$ in degree $1$. Sliding the surviving dot through $\rho$ gives the balancing relation over $A$. Write $E=CC^*$, with $C$ the cup at $1,2$ and two through strands. Bending identifies $\operatorname{Hom}(i,Ej)$ with $\operatorname{Hom}(C^*i,C^*j)$ up to shift. Both $C^*U$ and $C^*V$ are the two-point cup, with one additional circle for $U$. After delooping, they are sums of shifts of this cup. Composition through the cup over its endomorphism ring $A$ is therefore an isomorphism. Since $S\rho=\id_U$, the saddle acts by $u\otimes v\mapsto uv$. The two turnback dots act by $-y$ on the respective factors.

\subsection{The corner map}

By \eqref{eq:half-turn-bimodule}, each term of the negative twist model has braid cohomology only in degree $N$ after composition with $\Delta^d$ and application of $M$. Functorial truncation in the braid direction identifies the diagram with its cohomology row. Finite totalization and the derived trace preserve this equivalence. We suppress the shifts $(N,3N)$ and retain $\{p\}$.

Assume $p\ge1$. Put $Y=He$ and $Z=eH_\tau$, of bimodule types $(H,B)$ and $(B,H)$, respectively. Define the augmented complex $D$ by
\[
 D_j=B\otimes_A B\{-2j\},\quad j\ge0,\quad
 d_j=y_L+(-1)^j y_R,\quad j>0,\quad D_0\to B
\]
with augmentation given by multiplication. In the left $B$-basis $1,y_R$, the kernel of multiplication is free on $y_L-y_R$, and the kernel of $y_L\pm y_R$ is free on $y_L\mp y_R$. Exchanging $L,R$ gives the right-module calculation. Thus $D$ resolves $B$ and splits on each side.

The resulting row is the homological cone of
\begin{equation}\label{eq:trace-cone}
 \operatorname{Tot} C_\bullet
 \bigl(H,Y\otimes_B D_{\le p-1}\otimes_B Z\bigr)
 \ \longrightarrow\ C_\bullet(H,H_\tau)
\end{equation}
Here $D_{\le p-1}$ retains degrees $0,\ldots,p-1$ without the augmentation. The map is multiplication in $D$-degree zero and vanishes elsewhere. By \eqref{eq:turnback-bimodule}, $E_{j+1}$ contributes shift $1-2(j+1)+1=-2j$, and the dot differentials start with the difference in $D$. The twist changes only the right $H$-action on $Z$. Multiplying the source summand of bidegree $(\ell,j)$ by $(-1)^{\ell+j}$ converts the cone signs to $b+(-1)^\ell d_{\mathrm{coeff}}$. Negating the terms beyond a twist arrow reverses its sign. Cone degree $n$ and internal degree $t$ correspond to braid bidegree $(N-n,3N-p-t)$.

The first omitted term has cone degree $p+1$, so truncation preserves homology in degrees $n<p$.

\begin{lemma}\label{lem:corner-map}
Let $J=H$ or $xH$. In \eqref{eq:trace-cone}, use the full resolution $D$ without its augmentation, replace $Y$ by $Je$ and take target coefficients $J_\tau$. The induced map on homology identifies with
\[
 \HH_*(B,(eJe)_\tau)\longrightarrow\HH_*(H,J_\tau).
\]
On unnormalized chains, this map sends $z[b_1|\cdots|b_k]$ to the same tensor in $H$.
\end{lemma}
\begin{proof}
Put $Z=eH_\tau$ and $N=Je\otimes_B D\otimes_B Z$. Let $\mu\colon N\to J_\tau$ be multiplication after augmenting $D$. For any complex $M$ of $H$-bimodules, let $\iota_M$ denote the inclusion of unnormalized Hochschild chains from the corner. The inclusion preserves all bar faces even though it sends $1_B$ to $e$. Thus we have a commutative square of chain complexes
\[
\begin{array}{ccc}
 C_\bullet(B,eNe)&\xrightarrow{\ \iota_N\ }& C_\bullet(H,N)\\
 \big\downarrow{\scriptstyle (e\mu e)_*} && \big\downarrow{\scriptstyle \mu_*}\\
 C_\bullet(B,(eJe)_\tau)&\xrightarrow{\ \iota_{J_\tau}\ }& C_\bullet(H,J_\tau).
\end{array}
\]
We show that the left and top arrows are quasi-isomorphisms.

Since $D$ splits on the right, $D\otimes_B Z$ resolves $Z$. Its terms $B\otimes_A Z\{-2j\}$ are left $B$-free because $Z$ has left $A$-basis $e,ec^2,b$. Thus $N$ computes $Je\otimes_B^{\mathbf L}Z$. As $Ze=B_\tau$ is left $B$-free, $e\mu e$ identifies $eNe$ up to quasi-isomorphism with $eJe\otimes_B B_\tau\cong(eJe)_\tau$. This proves the assertion for the left arrow.

To check the top arrow, put $L=B_{\tau^{-1}}\otimes_B D\otimes_B Z$, using the restriction of $\tau$ to $B$ in the first factor. After augmenting $D$, the map $b\otimes z\mapsto b\tau^{-1}(z)$ identifies $B_{\tau^{-1}}\otimes_B Z$ with $eH$, with inverse $a\mapsto e\otimes\tau(a)$. Hence $L$ resolves $eH$ by left $B$-free modules. For a projective $(H,B)$-bimodule resolution $P'\to(Je)_\tau$ we obtain
\[
 P'\otimes_B eH \xleftarrow{\ \simeq\ } P'\otimes_B L
 \xrightarrow{\ \simeq\ } (Je)_\tau\otimes_B L \cong N .
\]
The arrows are quasi-isomorphisms by right $B$-projectivity of the terms of $P'$ and left $B$-freeness of the terms of $L$, respectively. The last isomorphism contracts $(Je)_\tau\otimes_B B_{\tau^{-1}}$ by $a\otimes b\mapsto a\tau(b)$. This computes $(Je)_\tau\otimes_B^{\mathbf L}eH$ even for $J=xH$.

The maps $\iota_M$ are natural in $M$. Since $e(-)e$ is exact and both bar functors preserve quasi-isomorphisms, we may check the claim on $P'\otimes_B eH$. Under $e(P'\otimes_B eH)e\cong eP'$, the coefficient map is $u\mapsto u\otimes e$. For a free bimodule $H\otimes_\ZZ B$, the two coefficients are $eH\otimes_\ZZ B$ and $H\otimes_\ZZ eH$. Both have zero higher Hochschild homology by cyclicity. On commutator quotients the inverse is $[p\otimes a]\mapsto[ap]$, since $[ap\otimes e]=[p\otimes ea]$. This proves the claim for direct sums and projective summands, hence for $P'$ by filtering the first-quadrant double complexes by resolution degree. The square now identifies the map induced by $\mu$ with the stated inclusion.
\end{proof}

\begin{proposition}\label{pr:trace-corner}
Let $r\ge1$ and $s\ge r+3$. Set $n=2r+4$ and $t=2n+2$. Then we have
\[
 \Kh^{8s-2r,\,20s-1-4r}(B_s;\ZZ)
 \cong
 \coker\!\left(
  \HH_n(B,B_\tau)_t \longrightarrow \HH_n(H,H_\tau)_t
 \right).
\]
\end{proposition}
\begin{proof}
For $d=2s+1$ and $p=4s+3$, we have $N-n=8s-2r$, $3N-p-t=20s-1-4r$, $n<p$ and $N-n-1>3d$. Proposition~\ref{pr:finite-trace} identifies the group with cone homology. In the exact sequence of \eqref{eq:trace-cone}, Lemma~\ref{lem:corner-hh} gives $\HH_{n-1}(B,B_\tau)_t=0$, and Lemma~\ref{lem:corner-map} identifies the preceding map.
\end{proof}

\section{The corner map and stable Khovanov homology}\label{sec:corner-index}

In \eqref{eq:arc-relations}, we have $|c|=1$ and $|x|=2$. A subscript on a Hochschild group denotes internal degree. In $B$, write $x=ex$ and $y=e(x-c^2)$. The twist \eqref{eq:rotation} interchanges $x,y$. Reversing both saddle signs conjugates the twist by $e-f$ on the output, leaving its restriction to $B$ unchanged.

\begin{theorem}\label{thm:corner-index}
For $m\ge2$, we consider the corner map
\[
 \kappa\colon\HH_{2m}(B,B_\tau)_{4m+2}
   \longrightarrow \HH_{2m}(H,H_\tau)_{4m+2}.
\]
The source is infinite cyclic. A generator maps to $2^{m-2}w_m$, where $w_m$ generates a free direct summand. Hence $\coker\kappa$ contains $\ZZ/2^{m-2}$ as a direct summand, trivial for $m=2$.
\end{theorem}

Exterior generators have homological degree one and divided-power generators degree two. We use $u^{[0]}=1$, $d(u^{[j]})=(du)u^{[j-1]}$ for $j>0$, and $(u+v)^{[j]}=\sum_{k=0}^j u^{[k]}v^{[j-k]}$. For exterior generators $\alpha,\beta$ and $j>1$, we have $(\alpha\beta)^{[j]}=0$. These identities can be checked over $\QQ$ using $u^{[j]}=u^j/j!$ because the integral chain groups are free.

\subsection{The image of the corner generator}\label{sec:corner-hh}

The bimodule resolution $P_B$ of $B$ is the tensor product of the two periodic resolutions of the dual numbers. For $z=x,y$, let $E_z$ be exterior and $U_z$ a divided-power generator, with
\[
 dE_z=z_L-z_R,\quad dU_z=(z_L+z_R)E_z ,
 \quad |E_z|=2,\quad |U_z|=4 ,
\]
where $L,R$ denote left and right coefficients and the bars denote internal degrees. In the basis $1,z_L,z_R,z_Lz_R$, we have $\operatorname{ann}(z_L\pm z_R)=(z_L\mp z_R)$, proving exactness in positive degrees.

\begin{lemma}\label{lem:corner-hh}
There is an isomorphism $\HH_*(B,B_\tau)\cong\HH_*(A,A)$ preserving both gradings. For $m\ge1$, we have
\[
 \HH_{2m-1}(B,B_\tau)_{4m+2}=0,\quad
 \HH_{2m}(B,B_\tau)_{4m+2}\cong\ZZ .
\]
With $W=U_x+U_y$, a generator of the latter group is represented by
\begin{equation}\label{eq:corrected-source}
 \xi_m=xW^{[m]}-xE_xE_y W^{[m-1]} .
\end{equation}
\end{lemma}
\begin{proof}
The twisted trace gives $dE_x=y-x$ and $dE_y=x-y$. Set $Z=E_x+E_y$. In the variables $E_x,Z,U_x,W$, we obtain
\[
 dU_x=(x+y)E_x,\quad dZ=0,\quad dW=(x+y)Z.
\]
Filter by degree in $Z,W$. The $E_x,U_x$ complex resolves $B/(y-x)$ periodically, so the augmentation $y\mapsto x$, $E_x,U_x\mapsto0$ is a quasi-isomorphism. The quotient has $dW=2xZ$, $dZ=0$, the trace complex for $A$. In internal degree $4m+2$, its degree $2m-1$ term vanishes and its degree $2m$ homology is $\ZZ xW^{[m]}$. Since $d(E_xE_y)=(y-x)Z$ and $E_xE_yZ=0$, the terms of \eqref{eq:corrected-source} have equal differentials. Their difference lifts $xW^{[m]}$.
\end{proof}

For the target of $\kappa$, we need a projective bimodule resolution $P$ of $H$. First suppress the vertices and set $C=A[c]/(c^3-2xc)$. Write
\[
 X=x_L,\quad Y=x_R,\quad p=c_L,\quad q=c_R
\]
in $C\otimes_\ZZ C$. Here $p,q$ denote path coefficients. Give the exterior generators $\alpha,\beta$ internal degrees $2,1$ and the divided-power generators $u,v$ degrees $4,3$, respectively. Define
\begin{equation}\label{eq:small-resolution}
 \begin{split}
 d\alpha&=X-Y,\quad d\beta=p-q,\\
 du&=(X+Y)\alpha,\\
 dv&=(p^2+pq+q^2-2X)\beta-2q\alpha .
 \end{split}
\end{equation}
Extend by the graded Leibniz rule. In particular, we have $d^2v=p^3-q^3-2X(p-q)-2q(X-Y)=0$.

Filter by weight in $\beta,v$ with weights $1,2$. The weight-preserving differential resolves $X=Y$ by extension of the dual-number resolution, since $C$ is free over $A$. On homology, the weight $-1$ component gives the periodic complex over $C\otimes_A C$ with alternating maps
\[
 p-q,\quad p^2+pq+q^2-2X .
\]
In $C[p]$ with $X=Y$, these monic factors multiply to $p^3-2Xp$. Each is a non-zero-divisor, so modulo their product each generates the annihilator of the other. The periodic complex has homology $C$ in degree zero only. The filtration is finite in each degree, proving exactness of the resolution.

Assign odd path parity to $c,\beta,v$ and even parity to $x,\alpha,u$. Path parity determines endpoints and contributes no differential signs. For $M=\alpha^i\beta^j u^{[k]}v^{[l]}$ and each initial vertex $I$, take the projective bimodule $He_I\otimes_\ZZ e_JH$, where $J=I$ for $j+l$ even and $J$ is the other vertex otherwise. Every term of \eqref{eq:small-resolution} preserves path parity and lifts uniquely once the initial vertex is fixed. For fixed outer vertices, the left coefficient determines the initial vertex of $M$, identifying the augmented complex with the corresponding parity summand of the resolution of $C$. Hence $P$ resolves $H$.

To compute $\kappa(\xi_m)$, we lift the inclusion $B\to H$ to a map of bimodule resolutions $P_B\to ePe$. On coefficients, it sends $y_L$ to $X-p^2$ and $y_R$ to $Y-q^2$. On generators, it is given by
\begin{equation}\label{eq:corner-comparison}
 \begin{aligned}
 E_x&\longmapsto\alpha,&
 E_y&\longmapsto\alpha-(p+q)\beta,\\
 U_x&\longmapsto u,&
 U_y&\longmapsto u+qv+(p+q)\alpha\beta.
 \end{aligned}
\end{equation}
Expand the divided powers in the commutative model. Each image has even path parity and hence lifts with both outer vertices $U$. Using $d(\alpha\beta)=(X-Y)\beta-(p-q)\alpha$, $p^3=2Xp$ and $q^3=2Yq$, we obtain
\[
 d\bigl(u+qv+(p+q)\alpha\beta\bigr)=(X+Y-p^2-q^2)\bigl(\alpha-(p+q)\beta\bigr).
\]
The $\alpha$ coefficient is $X+Y-2q^2-(p+q)(p-q)$, and $p^3=2Xp$ reduces the $\beta$ coefficient to $-(p+q)(X+Y-p^2-q^2)$. Substitution in \eqref{eq:small-resolution} verifies the other three differentials.

Let $\phi\colon P_B\to ePe$ denote this augmentation-preserving lift. For $J=H$ or $xH$, the composite
\[
 (eJe)_\tau\otimes_{B^e}P_B
 \xrightarrow{\ 1\otimes\phi\ } (eJe)_\tau\otimes_{B^e}ePe
 \longrightarrow J_\tau\otimes_{H^e}P
\]
computes the map of Lemma~\ref{lem:corner-map}. The second arrow includes both factors. To see this, choose comparison maps from $P_B$ and $P$ to the unnormalized bar resolutions of $B$ and $H$. The bar inclusion after comparison and the comparison after $\phi$ both lift $\id_B$ to maps $P_B\to e\,\mathrm{Bar}(H)e$. They are homotopic since $P_B$ is projective in each degree and $e(-)e$ is exact. Tensoring this homotopy with $(eJe)_\tau$ and including into the $H$-trace identifies the composite with the bar inclusion on homology.

For vertices $I,J$, a trace coefficient lies in $e_JHe_I$. A term $LMR$ contributes $Rh\tau(L)$ to the coefficient of $M$ for input $h$. Thus $q$ preserves the initial vertex, while $p$ changes it with sign $+$ from $U$ and $-$ from $V$. Both add one saddle. We use the path basis $1,c,x,c^2,xc,xc^2$ and suppress the vertex idempotents.

Put $D=2u+qv$. Substitution of \eqref{eq:corner-comparison} into \eqref{eq:corrected-source} gives the trace of
\begin{equation}\label{eq:corner-image}
 x\bigl(D^{[m]}+2(p+q)\alpha\beta D^{[m-1]}\bigr)
\end{equation}
with coefficient $x$ at $U$. The two contributions to the second term add because $E_xE_y$ maps to $-(p+q)\alpha\beta$. Since $xc^3=0$, the largest surviving index of $v$ is two in the first term and one in the second. The expansion
\[
 D^{[j]}=\sum_{i=0}^j 2^{j-i}q^i u^{[j-i]}v^{[i]}
\]
makes every surviving coefficient divisible by $2^{m-2}$. Write the image cycle as $2^{m-2}z_m$. Since the trace chain groups are free over $\ZZ$, the equality $2^{m-2}dz_m=0$ implies $dz_m=0$. Put $w_m=[z_m]$.

\begin{proof}[Proof of Theorem~\ref{thm:corner-index}]
In bidegree $(2m,4m+2)$, let $L_1,L_2,L_3$ extract the coefficient of $xc^2$ on the following generators, with $u^{[m-2]}$ suppressed.
\[
 (U,v^{[2]}),\quad
 (V,\alpha\beta v),\quad
 (V,v^{[2]}).
\]
The first entry specifies the initial vertex. Set $\lambda=L_1-L_2+L_3$.

The boundary coordinates below omit the common source factor $v^{[2]}u^{[m-2]}$.
\[
\begin{array}{c|c|rrr}
 I&\text{source}&L_1d&L_2d&L_3d\\ \hline
 U&xc\beta&-1&0&1\\
 U&x\alpha&-1&-1&0\\
 U&c^2\alpha&-2&-2&0\\
 V&xc\beta&-1&-2&-1\\
 V&x\alpha&0&0&0\\
 V&c^2\alpha&0&-2&-2
\end{array}
\]
Only the differential of a single exterior generator can hit $v^{[2]}$. To hit $\alpha\beta v$, we must differentiate $v^{[2]}$ or $u^{[m-1]}$. In the latter case, the source contains $\beta v u^{[m-1]}$ at $V$, where $X+Y$ acts by zero since $\tau(x)=-x$. The internal degree and path parity leave exactly the sources listed above. For example, the $V$ row for $xc\beta$ uses $d\beta=p-q$ with a negative left arrow and $-\beta\,dv=-2q\alpha\beta$. The $U$ row for $x\alpha$ uses $d\alpha=X-Y$ and the $-pq\alpha\beta$ term of $-\alpha\,dv$. In every row, we have $L_1d-L_2d+L_3d=0$, so $\lambda$ descends to homology.

In \eqref{eq:corner-image}, the terms $q^2v^{[2]}$ and $pq\alpha\beta v$ give the coordinates $(2^{m-2},2^{m-1},0)$. Thus
\[
 (L_1,L_2,L_3)(z_m)=(1,2,0),\qquad \lambda(w_m)=-1.
\]
Let $G$ be the target of $\kappa$. The map $z\mapsto-\lambda(z)w_m$ retracts $G$ onto $\ZZ w_m$. Since $\xi_m$ generates the source by Lemma~\ref{lem:corner-hh}, we have $\im\kappa=2^{m-2}\ZZ w_m$. Hence
\[
 G=\ZZ w_m\oplus\ker\lambda,\qquad
 \coker\kappa\cong \ZZ/2^{m-2}\oplus\ker\lambda .\qedhere
\]
\end{proof}

\subsection{Cokernels and ordinary Khovanov homology}
\label{sec:full-group}\label{sec:odd-corner}\label{sec:stable-proof}

Theorem~\ref{thm:corner-index} identifies one summand in even degree. To prove Theorem~\ref{th:stable}, we compute the full cokernel of the corner map in each parity.

\begin{proposition}\label{pr:full-group}
For $m\ge2$, the map $\kappa$ of Theorem~\ref{thm:corner-index} is injective and has target and cokernel
\[
 \begin{aligned}
 \HH_{2m}(H,H_\tau)_{4m+2}
     &\cong \ZZ^2\oplus(\ZZ/2)^2,\\
 \coker\kappa
     &\cong \ZZ\oplus(\ZZ/2)^2\oplus\ZZ/2^{m-2}.
 \end{aligned}
\]
\end{proposition}
\begin{proof}
Fix internal degree $4m+2$ in the trace of \eqref{eq:small-resolution}. Put $F_j=u^{[m-j]}v^{[j]}$ and $G_j=u^{[m-j-1]}v^{[j]}$, with negative divided powers zero. In degree $2m$, denote the following coefficient-generator pairs by $g_0,\ldots,g_5$ at $U$ and by $g_6,\ldots,g_{11}$ at $V$, in order.
\[
 x F_0,\quad c^2 F_0,\quad xc\alpha\beta G_0,\quad
 xc F_1,\quad xc^2\alpha\beta G_1,\quad xc^2 F_2.
\]
In degree $2m-1$, the only generator at each vertex is $xc^2\alpha G_0$. We denote the two generators by $s_U,s_V$. Indeed, $\alpha^i\beta^j u^{[k]}v^{[l]}$ has internal degree $2h-j-l$ for $h=i+j+2k+2l$, so its coefficient must have degree $4m+2-2h+j+l\in[0,4]$.

The incoming differential from degree $2m+1$ is
\[
\renewcommand{\arraystretch}{1.1}
\begin{array}{c|l|l}
 \text{source}& U&V\\ \hline
 c\beta F_0 & -g_1+g_7&-g_1-g_7\\
 \alpha F_0 & -g_1&-2g_6\\
 x\beta F_1 & -2g_2-g_3-g_4+g_9 &-g_3-2g_8-g_9\\
 c^2\beta F_1 &-4g_2-2g_3+2g_9&-2g_3-4g_8-2g_9\\
 c\alpha F_1 &-2g_2-2g_3-2g_8&2g_2-2g_8-2g_9\\
 xc\beta F_2 &-2g_4-g_5+g_{11}&-g_5-2g_{10}-g_{11}\\
 x\alpha F_2 &-2g_4-g_5-g_{10}&g_4\\
 c^2\alpha F_2 &-2g_4-2g_5-2g_{10}&2g_4-2g_{10}-2g_{11}\\
 xc^2\beta F_3&0&0\\
 xc\alpha F_3&0&0\\
 xc^2\alpha F_4&0&0
\end{array}
\]
For example, $x\beta F_1$ at $U$ contributes $-g_3+g_9$ from $d\beta$, $-g_4$ from $du$ and $-2g_2$ from $dv$ by the rule $h\mapsto Rh\tau(L)$. The degree constraint excludes the last row for $m=3$ and the last three for $m=2$.

Modulo the incoming boundaries, the unit relations give
\[
 g_1=g_7=g_4=0,\quad g_{11}=g_5,\quad
 g_{10}=-g_5,\quad g_9=2g_2+g_3.
\]
Substitution leaves $2g_6=2T=0$, where $T=g_2+g_3+g_8$. Replacing $g_8$ by $T$ is unimodular. With respect to the bases $(g_0,g_2,g_3,g_5)$ and $(s_U,s_V)$, the outgoing differential on the free part has matrix
\[
 \begin{pmatrix}-1&1&-2&0\\0&-1&0&0\end{pmatrix}.
\]
Its target is free, so it kills $g_6,T$. The kernel is $\ZZ R_0\oplus\ZZ g_5\oplus(\ZZ/2)g_6\oplus(\ZZ/2)T$, where $R_0=2g_0-g_3$.

Dividing \eqref{eq:corner-image} by $2^{m-2}$ gives
\[
 4g_0+4g_2+4g_8+2g_3+2g_4+2g_{10}+g_5
     = 2R_0-g_5
\]
modulo boundaries. In the basis $R_0,2R_0-g_5$ of the free part, $\im\kappa$ is generated by $2^{m-2}(2R_0-g_5)$.
\end{proof}

\begin{proposition}\label{pr:odd-corner}
For $m\ge2$, there are bases of the free parts in which the corner map has the form
\[
 \HH_{2m+1}(B,B_\tau)_{4m+2}\cong\ZZ
 \longrightarrow
 \HH_{2m+1}(H,H_\tau)_{4m+2}\cong\ZZ^3\oplus T_m,
 \quad 1\longmapsto(2^{m-1},0,0,0).
\]
In particular, its cokernel is $\ZZ^2\oplus T_m\oplus\ZZ/2^{m-1}$.
\end{proposition}

\begin{proof}
By Lemma~\ref{lem:corner-hh}, $ZW^{[m]}$ generates the source, where $Z=E_x+E_y$. It is a cycle since $Z^2=0$, and the dual-number trace has no incoming boundaries in this internal degree. Its image under \eqref{eq:corner-comparison} has trace coefficient $1$ at $U$ and is represented by
\begin{equation}\label{eq:odd-image}
 (2\alpha-(p+q)\beta)(2u+qv)^{[m]} .
\end{equation}

Index the rows in Proposition~\ref{pr:full-group} by $0\le j\le10$. Write $b_j$ and $b_{j+11}$ for the respective sources at $U$ and $V$. Set $b_8,b_9,b_{10},b_{19},b_{20},b_{21}$ to zero for $m=2$, and $b_{10},b_{21}$ to zero for $m=3$.

Put $J_j=u^{[m+1-j]}v^{[j]}$. The differential from degree $2m+2$ is given below, omitting sources with negative divided-power indices.
\[
\renewcommand{\arraystretch}{1.06}
\begin{array}{c|l|l}
 \text{source}& U&V\\ \hline
 \alpha\beta F_1&-b_3+b_4-b_{15}&b_4-2b_{13}+b_{15}\\
 J_2&-2b_2+2b_3-2b_4+2b_6-b_7+b_{14}&-b_3+2b_{13}-2b_{15}\\
 c\alpha\beta F_2&-2b_5+b_7-b_{18}&b_7-2b_{16}+b_{18}\\
 cJ_3&2b_5-2b_7+2b_{16}&-2b_5+2b_{16}-2b_{18}\\ \hline
 x\alpha\beta F_3&-b_8+b_9-b_{20}&b_9+b_{20}\\
 c^2\alpha\beta F_3&-2b_8+2b_9-2b_{20}&2b_9-2b_{19}+2b_{20}\\
 xJ_4&2b_8-2b_9-b_{10}+b_{19}&-b_8-2b_{20}\\
 c^2J_4&2b_8-4b_9+2b_{19}&-2b_8+2b_{19}-4b_{20}\\
 xc\alpha\beta F_4&b_{10}-b_{21}&b_{10}+b_{21}\\
 xcJ_5&-2b_{10}&-2b_{21}
\end{array}
\]
The degree constraint permits only two further sources, $xc^2\alpha\beta F_5$ and $xc^2J_6$ at either vertex, both with zero differential. For $J_2$ at $U$, $du$ contributes $2b_6-b_7$. The $p^2,q^2$ terms of $dv$ cancel since $\tau(c)^2=-c^2$, leaving $b_{14}-2b_2+2b_3-2b_4$.

Modulo the boundaries in the first four rows, we obtain
\[
 \begin{aligned}
 b_3&=2b_{13}-2b_{15}, & b_4&=2b_{13}-b_{15},\\
 b_7&=2b_5+b_{18}, & b_{14}&=2b_2-2b_3+2b_4-2b_6+b_7,
 \end{aligned}
\]
and $2D_0=0$ for $D_0=b_5+b_{18}-b_{16}$. Replacing $b_{18}$ by $D_0$ is unimodular and leaves the other generators of this block free. The second block occurs for $m\ge3$ and gives
\[
 b_8=2b_9,\quad b_{20}=-b_9,\quad b_{19}=b_{10}-2b_9,\quad
 4b_9=0.
\]
For $m\ge4$, we also have $b_{21}=b_{10}$ and $2b_{10}=0$. Substitution leaves no further relations. The torsion subgroup $T_m$ has generators $D_0,b_9,b_{10}$ of orders $2,4,2$, respectively, omitting absent generators.

The outgoing differential in Proposition~\ref{pr:full-group} kills $T_m$. Its kernel on the free part has basis
\[
 \begin{aligned}
 K&=b_0-2b_1+b_{11},\\
 L&=b_2-b_{13}+b_{15}+b_{17},\\
 M&=b_5-2b_6+b_{16}-2b_{17}.
 \end{aligned}
\]
The kernel on $b_0,b_1,b_{11},b_{12}$ is $\ZZ K$. On $(b_2,b_5,b_6,b_{13},b_{15},b_{16},b_{17})$ the kernel equations give $(a,b,-2b,-a,a,b,a-2b)$ for $a,b\in\ZZ$.

The terms of \eqref{eq:odd-image} with $v$-index at most two sum to
\[
 -2^m K + 2^{m-1}
  (2b_4-b_3-b_{14}+b_7-b_5-b_{16})
   = 2^{m-1}(-2K-2L-M)
\]
modulo boundaries. For $m\ge3$, the relations $c^3=2xc$, $c^4=2xc^2$ and $c^5=0$ reduce the sum of the remaining terms to $2^{m-2}(2b_9-b_8-b_{19}+b_{10})=2^{m-1}b_9=0$ since $4b_9=0$. The coefficient of $M$ is $-1$ in $-2K-2L-M$, so this vector is primitive.
\end{proof}

\begin{proof}[Proof of Theorem~\ref{th:stable}]
Set $d=2s+1$, $N=4d=8s+4$ and $p=4s+3$. For $m=r+2$, $n=2m$ and $t=4m+2$, Proposition~\ref{pr:trace-corner} reduces \eqref{eq:lower-stable} to $\coker\kappa$. Theorem~\ref{thm:corner-index} gives the summand $\ZZ/2^r$ and Proposition~\ref{pr:full-group} computes its complement.

For \eqref{eq:upper-stable}, we take $m=r+1$, $n=2m+1$ and $t=4m+2$. Then we obtain
\[
 N-n=8s+1-2r,\quad 3N-p-t=20s+3-4r.
\]
For $s\ge r+2$, we have $n<p$ and $N-n-1>3d$. Proposition~\ref{pr:finite-trace} and Lemma~\ref{lem:corner-map} give the exact sequence of the untruncated cone \eqref{eq:trace-cone}. The corner map in degree $n-1=2m$ is injective by Proposition~\ref{pr:full-group}, so the degree-$n$ cokernel of Proposition~\ref{pr:odd-corner} gives \eqref{eq:upper-stable}.

For $s=r+3$ and $r\ge2$, the summand $\ZZ/2^r$ excludes a three-braid presentation by \cite[Theorem~1.2]{Sch}. Any braid on fewer strands stabilizes to three strands. Thus $B_{r+3}$ has braid index four and $e_2(B_{r+3})\ge r$.
\end{proof}

\begin{remark}\label{rm:shift}
Set $n=2r+4$ in \eqref{eq:lower-stable} and $n=2r+3$ in \eqref{eq:upper-stable}. In each stated range, replacing $B_s$ by $L_{2s+1,p}$ for $p>n$ increases the quantum degree by $4s+3-p$ and leaves the group unchanged. The first omitted cone term has degree $p+1>n+1$.
\end{remark}

\subsection{Reduced Khovanov homology}\label{sec:reduced}

Mark the fourth output strand of $\sigma_1^{-p}\Delta^d$. The subcomplex with marked circle labelled $X$, shifted by $\{1\}$, computes $\red$. Set $D_1=0$ and $D_r=\ZZ/2$ for $r\ge2$.

\begin{theorem}\label{thm:reduced}
For $r\ge1$, we have
\[
\begin{aligned}
 \widetilde{\Kh}^{8s-2r,\,20s-4r}(B_s;\ZZ)
   &\cong \ZZ^2\oplus\ZZ/2\oplus\ZZ/2^r,
   && s\ge r+3,\\
 \widetilde{\Kh}^{8s+3-2r,\,20s+6-4r}(B_s;\ZZ)
   &\cong \ZZ^2\oplus D_r\oplus\ZZ/2^r,
   && s\ge r+1.
\end{aligned}
\]
\end{theorem}

\paragraph{The marked trace.}

Precomposition by $x$ inserts the marked dot in the boundary collar and commutes with the tangle maps and homotopies. Trace evaluation with coefficients $xM(W)$ lands in the marked subcomplex. For $W=ij^*$, these coefficients are $xHe_i\otimes_\ZZ e_jH\{2\}$. As in Lemma~\ref{lem:trace-zero}, cyclicity gives $e_jH\otimes_H^{\mathbf L}xHe_i\{2\}\cong e_jxHe_i\{2\}$, the image of the marked dot on $\mathcal F(j^*i)$ under bending. The marked functors are additive on tangles, so the cube and truncation arguments of Proposition~\ref{pr:finite-trace} apply after the common shift $\{1\}$.

The cup equivalences, their inverses and their homotopies commute with the boundary dot, so they restrict to its image. We apply functorial truncation in the braid direction separately to $M$ and $xM$. Naturality for the inclusion $xM\hookrightarrow M$ and for multiplication $M\xrightarrow{x}xM$ identifies both maps on the resulting cohomology rows, with the grading shifts understood. This argument requires no exactness assumption on $M\mapsto xM$.

Since $eH$ is left $A$-free, the marked identity and turnback coefficients are $xH_\tau$ and $xHe\otimes_A eH_\tau\{1\}$, respectively. Taking $J=xH$ in Lemma~\ref{lem:corner-map} gives the marked corner map
\begin{equation}\label{eq:marked-corner}
 \HH_n(B,xB_\tau)_t\longrightarrow\HH_n(H,xH_\tau)_t.
\end{equation}
For $n<p$ and $N-n-1>3d$, cone homology in bidegree $(n,t)$ computes reduced homology in bidegree $(N-n,3N-p-t+1)$.

\paragraph{Cokernels of the marked corner maps.}

On $xB_\tau$, left multiplication by $x$ vanishes. In the trace, we have $dE_x=y-x$ and $dU_x=(x+y)E_x$, so the $E_x,U_x$ differential is multiplication by $y$ in every positive degree. Its homology is $xB/xyB\cong\ZZ$ in degree zero only. The remaining differential on $Z=E_x+E_y$, $W=U_x+U_y$ vanishes as in Lemma~\ref{lem:corner-hh}. In degree $n$, the source homology is infinite cyclic at $t=2n+2$ and zero elsewhere. Generators lift to $\xi_m$ of \eqref{eq:corrected-source} for $n=2m$ and $xZW^{[m]}$ for $n=2m+1$. At this $t$, the degree-$(n-1)$ source vanishes, so the cone homology is the cokernel of \eqref{eq:marked-corner}.

The marked target consists of the rows with coefficients $x,xc,xc^2$. The rule $h\mapsto Rh\tau(L)$ preserves $xH$, and the marked inclusion sends each basis vector to itself.

\begin{proof}[Proof of Theorem~\ref{thm:reduced}]
For $m=r+2$, $n=2m$ and $t=4m+2$, we omit $g_1,g_7$ in Proposition~\ref{pr:full-group} and retain the incoming rows with coefficients in $xH$. Elimination gives
\[
 g_4=0,\quad g_{11}=g_5,\quad g_{10}=-g_5,\quad
 g_9=2g_2+g_3,\quad 2(g_2+g_3+g_8)=0.
\]
The source $\alpha F_0$ at $V$ has coefficient $1$ and drops out, removing the relation on $g_6$. Restriction of the outgoing map leaves free generators $R_0,g_5,g_6$ and one $\ZZ/2$ summand. Quotienting by $2^{m-2}(2R_0-g_5)$ gives the first formula.

For $m=r$, $n=2m+1$ and $t=4m+4$, the degree-$n$ generators at $U$ are
\[
 xc\beta F_0,\quad x\alpha F_0,\quad
 xc^2\beta F_1,\quad xc\alpha F_1,\quad xc^2\alpha F_2.
\]
Denote these generators by $a_0,\ldots,a_4$ at $U$ and $a_5,\ldots,a_9$ at $V$. For $m=1$, we set the absent $a_4,a_9$ to zero. The incoming differential is
\[
\begin{array}{c|l|l}
\text{source}&U&V\\ \hline
 x\alpha\beta F_1&-a_2+a_3-a_8&a_3+a_8\\
 xJ_2&2a_2-2a_3-a_4+a_7&-a_2-2a_8\\
 xc\alpha\beta F_2&a_4-a_9&a_4+a_9\\
 xcJ_3&-2a_4&-2a_9
\end{array}
\]
with the last two rows omitted for $m=1$. The only other sources allowed by the internal degree, $xc^2\alpha\beta F_3$ and $xc^2J_4$, have zero differential. The relations reduce to
\[
 a_8=-a_3,\quad a_2=2a_3,\quad a_7=a_4-2a_3,\quad
 a_9=a_4,\quad 2a_4=0 .
\]
With targets $xc^2F_0$ at $U,V$, the only nonzero columns are $(-1,1),(-1,0),(-1,-1)$ for $a_0,a_1,a_5$, respectively. The kernel modulo boundaries has free basis $K'=a_0-2a_1+a_5$, $a_3$, $a_6$ and torsion $D_m$. The marked source generator maps to
\[
 x(2\alpha-(p+q)\beta)(2u+qv)^{[m]} .
\]
The terms of $v$-index zero and one give $-2^m K'+2^{m-1}(2a_3-a_2-a_7)$, where $2a_3-a_2-a_7=2a_3-a_4$. The only possible higher term, $2^{m-1}a_4$, vanishes since $a_4$ is absent for $m=1$ and $2a_4=0$ for $m\ge2$. Thus the image is $2^m(-K'+a_3)$, giving the second cokernel.

For $d=2s+1$, $p=4s+3$ and $N=8s+4$, the bidegree is $(N-n,3N-p-t+1)$. The inequalities $n<p$ and $N-n-1>3d$ hold for $s\ge r+3$ in even degree and $s\ge r+1$ in odd degree.
\end{proof}

\section{Torsion beyond the stable range}\label{sec:beyond}

\subsection{Divisibility and projection of the corner classes}\label{sec:endpoint}

Only the identity column in Proposition~\ref{pr:trace-corner} requires the degree bound of Proposition~\ref{pr:finite-trace}.

\begin{lemma}\label{lem:all-turnback}
For odd $d>0$, \eqref{eq:trace-eval} is a quasi-isomorphism for $E\Delta^d$. Its source has cohomology $A\{3N+1\}$ in degree $N=4d$ and zero otherwise. The generators $1,x$ have quantum degrees $3N+1,3N-1$, respectively. The two $y$-actions in \eqref{eq:turnback-bimodule} coincide on cohomology.
\end{lemma}

\begin{proof}
By \eqref{eq:half-turn-bimodule} and \eqref{eq:turnback-bimodule}, the source computes $\HH_*(H,He\otimes_A eH_\tau)$ up to shifts. Since $He$ is right $A$-free and left $H$-projective, cyclicity identifies this group with $\HH_*(A,eH_\tau e)$. The left and right variables act on $eH_\tau e=B_\tau$ by $x,y$, respectively, making it free of rank one over $A\otimes_\ZZ A$. Only length zero survives, with group $B/(x-y)=A$. The turnback actions are multiplication by $y$ and $\tau(y)=x$, equal in this quotient.

Sliding the cap through one half-twist rotates its endpoints by a half-turn. Figure~\ref{fig:cap-slide} illustrates the slide for $d=1$. Removing the resulting curl leaves a half-twist on the other two strands. After $d$ slides, the turnbacks lie at opposite pairs $12$ and $34$, with a two-strand braid on the remaining endpoints. Closure joins these strands at each end, producing an unknot by curl removal. By naturality, the Reidemeister equivalences intertwine \eqref{eq:trace-eval} up to common shifts.

\begin{figure}[htbp]
\centering
\begin{tikzpicture}[ut diagram,scale=0.8]
  \def\crossAt#1#2#3#4{%
    \begin{scope}[shift={(#1,#2)}]
      \draw[#4] (17,0) .. controls +(0,7) and +(0,-7) .. (0,16);
      \draw[#3,ut over] (0,0) .. controls +(0,7) and +(0,-7) .. (17,16);
    \end{scope}}
  \draw (0,0)--(0,16) (51,32)--(51,48) (34,64)--(34,92) (51,64)--(51,92);
  \draw[utBlue] (51,0)--(51,16) (0,32)--(0,48)
    (0,64) arc[start angle=180,end angle=0,radius=8.5];
  \crossAt{17}{0}{utInk}{utBlue}
  \crossAt{0}{16}{utInk}{utBlue}
  \crossAt{34}{16}{utInk}{utBlue}
  \crossAt{17}{32}{utInk}{utBlue}
  \crossAt{0}{48}{utBlue}{utBlue}
  \crossAt{34}{48}{utInk}{utInk}
  \draw[ut guide] (-6,63) -- (-10,63) -- (-10,1) -- (-6,1);
  \node[left] at (-10,32) {$\Delta$};
  \draw[ut guide] (-6,91) -- (-10,91) -- (-10,66) -- (-6,66);
  \node[left] at (-10,78.5) {$E$};
  \foreach \offset in {0,125,250}{
    \draw[utBlue] (\offset,92) arc[start angle=180,end angle=360,radius=8.5];
  }
  \foreach \offset in {125,250}{
    \begin{scope}[shift={(\offset,0)}]
      \draw[utBlue] (34,0) arc[start angle=180,end angle=0,radius=8.5];
      \draw (0,0) .. controls +(0,23) and +(0,-14) .. (17,38)
            (17,0) .. controls +(0,23) and +(0,-14) .. (34,38)
            (17,54) .. controls +(0,14) and +(0,-23) .. (34,92)
            (34,54) .. controls +(0,14) and +(0,-23) .. (51,92);
      \ifnum\offset=125
        \crossAt{17}{38}{utInk}{utInk}
      \else
        \draw (17,38) -- (17,54) (34,38) -- (34,54);
      \fi
    \end{scope}
  }
  \foreach \x/\txt in {88/slide,213/resolve}{
    \draw[ut guide,-{Stealth[length=4pt]}] ({\x-21},46) -- node[above=1pt] {\txt} ({\x+21},46);
  }
  \begin{scope}[shift={(367,46)}]
    \draw[utBlue] (0,26) arc[start angle=180,end angle=360,radius=8.5]
                  (34,-26) arc[start angle=180,end angle=0,radius=8.5];
    \draw (0,-26) .. controls +(0,29) and +(0,-29) .. (34,26)
          (17,-26) .. controls +(0,29) and +(0,-29) .. (51,26);
    \foreach \x/\r in {0/6,17/19}{
      \draw[black!67,line width=.9pt] (\x,26) arc[start angle=0,end angle=180,radius=\r]
        -- ++(0,-52) arc[start angle=180,end angle=360,radius=\r];
    }
    \foreach \x/\r in {34/19,51/6}{
      \draw[black!67,line width=.9pt] (\x,26) arc[start angle=180,end angle=0,radius=\r]
        -- ++(0,-52) arc[start angle=0,end angle=-180,radius=\r];
    }
  \end{scope}
  \draw[ut guide,-{Stealth[length=4pt]}] (309,46) -- node[above=1pt] {close} (339,46);
  \node[anchor=base] at (25.5,-18) {$E\Delta$};
  \node[anchor=base] at (150.5,-18) {One crossing};
  \node[anchor=base] at (275.5,-18) {$J$};
  \node[anchor=base] at (392.5,-18) {$\widehat J$};
\end{tikzpicture}
\caption{Sliding the cap through $\Delta$ and removing the curl moves the cap to inputs $3,4$. The straight resolution of the remaining crossing gives $J$. The four gray arcs close $J$ into a single circle.}
\label{fig:cap-slide}
\end{figure}
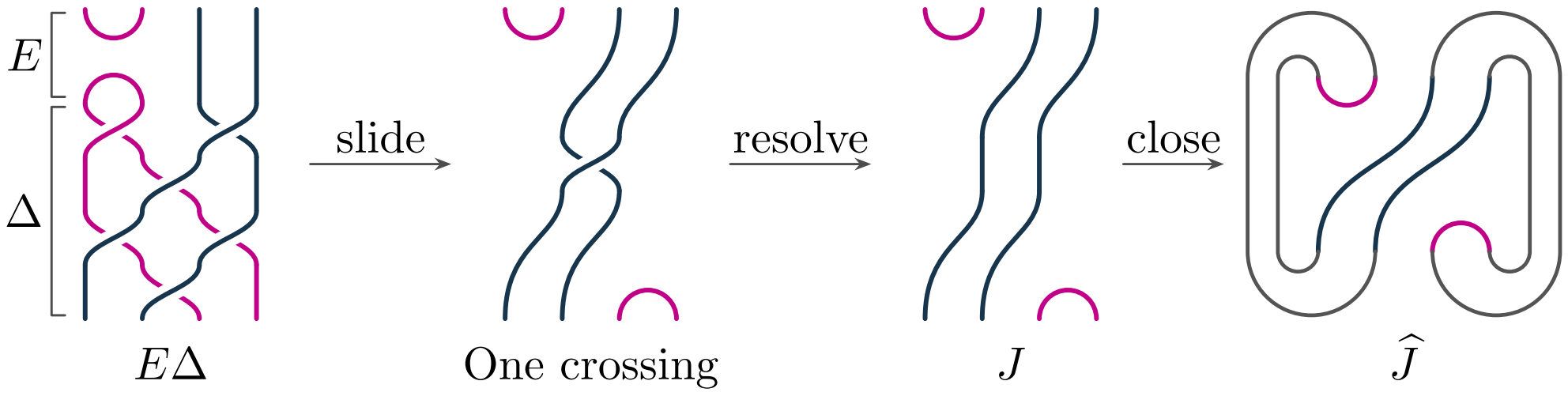

Resolve the two-strand braid. Every state with a turnback has through degree zero, so its evaluation is a quasi-isomorphism by Lemma~\ref{lem:trace-zero}. The remaining matching $J$ has an output cup at $12$, an input cap at $34$ and two through strands. Bending as in \eqref{eq:turnback-bimodule} gives $M(J)\cong He\otimes_A eH$ up to shift, with the surviving dot acting by $x$ and $-y$ on the respective sides because the caps lie on opposite pairs. By cyclicity, the same calculation with $x,-y$ gives rank two in length zero and zero in positive lengths. The closure of $J$ is one circle. Since $U^*JU$ has three circles, both trace surgeries merge circles. The labels $1,1,z$ map to $z$ for $z=1,X$. This surjection between free groups of rank two is an isomorphism. All vertex cofibers vanish, so Lemma~\ref{lem:trace-cube} gives the assertion for the braid.
\end{proof}

\begin{proposition}\label{pr:all-divisibility}
For $1\le r\le s$, set $h=8s-2r$ and $Q=24s+2-4r$. There is a class $w_{s,r}\in\Kh^{h,Q}(T(4,4s+2);\ZZ)$ and an exact sequence
\[
 \ZZ\xrightarrow{\ 1\mapsto 2^rw_{s,r}\ }
 \Kh^{h,Q}(T(4,4s+2);\ZZ)
 \longrightarrow \Kh^{h,Q-4s-3}(B_s;\ZZ)\longrightarrow 0.
\]
Here $w_{s,r}$ is the trace evaluation of $w_{r+2}$ from Theorem~\ref{thm:corner-index}.
\end{proposition}

\begin{proof}
Set $d=2s+1$, $p=4s+3$, $n=2r+4$ and $t=2n+2$. Then we have $N-n=h$, $3N-t=Q$ and $p>n$. Restore the shift $\{p\}$ in the negative twist model. In both the trace and the closure, quotient by the identity column $\Delta^d$. The quotient has columns $E_{j+1}\Delta^d$, $0\le j<p$. By Lemma~\ref{lem:all-turnback}, $\mathcal E$ vanishes on each column and hence, by exactness, on the quotient.

Removing the cone shift identifies the traced quotient with the source of \eqref{eq:trace-cone}. Each column has homology $A$ in length zero, in internal degrees $2j,2j+2$. Since the two dot actions agree, the differential is zero for odd $j$ and $\pm2x$ for positive even $j$. There are no higher differentials. At $t=2n+2$, the $x$ term in column $n$ generates $\ZZ$, and column $n-1$ vanishes. Even when $p=n+1$, truncation leaves this group unchanged because the omitted incoming differential from $n+1$ is zero.

The truncation respects the augmentation, so Lemma~\ref{lem:corner-map} identifies the traced connecting map with $\pm\kappa$. Naturality of the connecting maps sends the corresponding generator for the closed quotient to the evaluation of $\pm2^r w_{r+2}$. Choose its sign to obtain $2^rw_{s,r}$. Exactness, vanishing in degree $n-1$ and removal of the shift $\{p\}$ give the sequence.
\end{proof}

To prove that $w_{s,s}$ is primitive, we need to know how full-twist deletion acts on $\xi_{s+2}$. We determine the coefficient using the projection from $\Delta^{2s+1}$ to $\Delta^{2s}$.

For $s\ge0$, let $\pi$ resolve all six crossings of the leftmost $\Delta$ in $\Delta^{2s+1}$ by straight strands. This projection has bidegree $(0,-6)$.

For even powers, the sign calculation in \eqref{eq:rotation} identifies the action of $\Delta^{2s}$ on the cups and on $H$ with the identity up to shifts $(8s,24s)$. Removing these shifts identifies $M(\Delta^{2s+1})\to M(\Delta^{2s})$ in the derived category of $H$-bimodules with
\begin{equation}\label{eq:fixed-proj}
 M(\Delta)\longrightarrow M(I)=H.
\end{equation}
We suppress the quantum shift of $\pi$. Delooping expresses $W'j$ as a sum of shifted cups, so Yoneda composition gives $M(W)\otimes_H M(W')\cong M(WW')$ for crossingless diagrams. It also gives left projectivity of $M(W)$, and bending $W$ gives right projectivity. Thus ordinary tensor products of these bounded complexes compute derived tensor products. Tensor \eqref{eq:fixed-proj} with $M(\Delta^{2s})$ and replace this factor by its sole cohomology bimodule via canonical truncations. This commutes with projection and restriction to the corner. The identification with $H_\tau$ is unique up to sign because the degree-zero central units of $H$ are $\pm1$.

Restriction of \eqref{eq:fixed-proj} to the corner induces the graded components
\[
 \Pi_s\colon \HH_{2s+4}(B,B_\tau)_{4s+10}
      \longrightarrow \HH_{2s}(B,B)_{4s+4}.
\]
The braid bidegrees are $(6s,20s+2)$ and $(6s,20s-4)$. The Hochschild length drops by four because $\Delta$ shifts cup degree by four. On bar chains, the corner inclusion commutes with projection from twisted to untwisted coefficients.

On $P_B$, let $D_z$ lower the divided-power index of $U_z$ by one for $z=x,y$, with negative indices interpreted as zero. The divided-power differential makes these commuting chain maps of bidegree $(-2,-4)$. Acting on the resolution factor, they commute with each map in a zigzag of coefficient complexes. Since $P_B$ is a bounded-below projective resolution, this computes their action on the derived trace of bounded coefficients. For $s>0$, we have
\begin{equation}\label{eq:lowering}
 D_x\Pi_s(\xi_{s+2})=D_y\Pi_s(\xi_{s+2})
     =\Pi_{s-1}(\xi_{s+1}),
\end{equation}
since $D_x\xi_m=D_y\xi_m=\xi_{m-1}$ for $m\ge2$ and \eqref{eq:fixed-proj} fixes the signs simultaneously.

\begin{lemma}\label{lem:base-proj}
The map $\Pi_0$ sends $\xi_2$ to $\pm xy$.
\end{lemma}
\begin{proof}
Apply the turnback quotient argument of Proposition~\ref{pr:all-divisibility} with $d=1$, $p=5$, $N=n=4$, $t=10$. The comparison and connecting map require only odd $d$, even $n$ and $p>n$. They give
\[
 \HH_4(B,B_\tau)_{10}\longrightarrow
 \Kh^{0,2}(\widehat\Delta;\ZZ)\longrightarrow
 \Kh^{0,-3}(L_{1,5};\ZZ)\longrightarrow0.
\]
Write $1^{-k}=\sigma_1^{-k}$. For $L_{1,5}=\widehat{P\sigma_1^{-3}}$, cycle $2132\,1^{-3}$ to $2\,1^{-3}\,213$ and destabilize to $2\,1^{-3}\,21$. Cycling gives $1^{-3}\,212=1^{-2}\,21$, then $1^{-1}\,2$. Two destabilizations give the unknot, so the last group vanishes. In the middle group, the only degree-zero generator of quantum degree two labels all four circles by $X$. It has zero differential since $X^2=0$ and no incoming chains. Projection sends it to the lowest generator of the four-component unlink.

In $\HH_0(B,B)_4=\ZZ xy$, the class $-xy$ evaluates on $I$ to $X^{\otimes4}$ because each surgery splits a dotted circle by $\Delta_{\mathrm{Frob}}(X)=X\otimes X$. Commutativity with projection and surjectivity of the first map give $\Pi_0(\xi_2)=\pm xy$.
\end{proof}

In the untwisted trace of $B$, resolution monomials of homological degree $2s$ have internal degree $4s$. In internal degree $4s+4$, the coefficients are therefore multiples of $xy$. The classes
\[
 xy U_x^{[j]} U_y^{[s-j]},\quad 0\le j\le s,
\]
are cycles since $x^2=y^2=0$ and receive no boundaries since $dE_x=dE_y=0$. The remaining generators contain $E_xE_y$ and have order dividing two, as $d(yE_yU_x^{[j+1]}U_y^{[s-1-j]})=2xyE_xE_yU_x^{[j]}U_y^{[s-1-j]}$. Applying $D_x^jD_y^{s-j}$ extracts the $j$th free coefficient. By \eqref{eq:lowering} and Lemma~\ref{lem:base-proj}, all coefficients have the same sign and absolute value one. Thus we obtain
\begin{equation}\label{eq:even-corner}
 \Pi_s(\xi_{s+2})=\pm xy (U_x+U_y)^{[s]}
       \quad\text{modulo torsion}.
\end{equation}

We now follow \eqref{eq:even-corner} through the corner map to the untwisted trace of $H$. The small resolution \eqref{eq:small-resolution} gives
\begin{equation}\label{eq:even-trace}
 \HH_{2s}(H,H)_{4s+4}=\ZZ\eta_s,\quad
 \eta_s=[xc^2u^{[s]}\text{ at }U].
\end{equation}
The internal degree of $\alpha^i\beta^j u^{[k]}v^{[l]}$ in homological degree $h$ is $2h-j-l$. Since coefficients have degree at most four, only $xc^2u^{[s]}$ at $U,V$ can occur. Both are cycles. An incoming term must differentiate one exterior generator. In the untwisted trace, we have $d\alpha=0$, while $d(xc\beta u^{[s]})$ is the difference of the two generators up to sign. This gives \eqref{eq:even-trace}. By \eqref{eq:corner-comparison}, the image of \eqref{eq:even-corner} is
\[
 \pm2^s\eta_s,
\]
since $xy=-xc^2$, $xc^3=0$ and the target is torsion-free.

\begin{lemma}\label{lem:even-evaluation}
The evaluation of $\eta_1$ generates $\Kh^{6,16}(\widehat{\Delta^2})\cong\ZZ$.
\end{lemma}
\begin{proof}
For the saddle $E\Delta^2\to\Delta^2$, we first prove surjectivity of trace evaluation on the source in bidegree $(6,17)$. Sliding the cap through both half-twists returns it to $12$ and leaves two positive crossings on $34$. Reversing one strand at $12$ changes three crossing signs per half-twist, giving shift $(6,18)$. The closure is the split union of the unknot and $T(2,2)$.

Removing the shift gives bidegree $(0,-1)$. Project the two remaining crossings to their zero-resolutions. All states in the kernel have through degree zero, so Lemma~\ref{lem:trace-zero} gives a quasi-isomorphism on the kernel. The all-zero state has three circles. The first one-resolution merges two circles and each subsequent one adds at most one. A state with $j>0$ ones has at most $j+1$ circles and quantum degree at least $2+j-(j+1)=1$. Thus projection induces an isomorphism in quantum degree $-1$ on both complexes.

The lowest generator of the closure of $E$ is $X^{\otimes3}$. In the $U,U$ block, $U^*EU$ has three circles. The surgery at $12$ merges the two turnbacks and that at $34$ splits the remaining circle. Hence the labels $1,X,X$ map to $X^{\otimes3}$, proving surjectivity.

Ren's isomorphism \cite[Theorem~2.1(1), equation~(20)]{Ren} for $n=4$, $(p,q)=(3,1)$ is the inclusion of the one-resolution at the last crossing of $(123)^4$. Cycle this crossing to the front and reverse the strand numbering by rotation. This preserves the closure and writes the full twist as $\sigma_1\gamma$ with the selected crossing first.

The local differential of $E\sigma_1$ maps $E$ to $EE$. Deloop the extra circle of $EE$. By the counit identity, the component to the $X$-summand is $\pm\id$, so cancellation leaves the $1$-summand in degree one. On this summand, $S\sigma_1$ merges the circle into the turnback by the identity. Stacking with $\gamma$ identifies the saddle up to sign with Ren's inclusion from $\Kh^{0,-1}(T(2,2)\sqcup O)$ to $\Kh^{6,16}(T(4,4))$, where $O$ is the unknot. Naturality and surjectivity before the saddle imply that the evaluation of $\eta_1$ generates the target by \eqref{eq:even-trace}.

An independent check uses the zero-resolution $(123)^3 12$. At quantum degree $15$, chain ranks in degrees four through seven are $1120,1487,1097,442$. The intervening maps have ranks $748,739,358$ and only unit nonzero Smith factors. Thus both middle groups vanish, and the long exact sequence gives the same isomorphism in $(6,16)$. The script \texttt{check\_base.py} computes these matrices from the signed cube.
\end{proof}

\subsection{Full-twist deletion maps}\label{sec:delete}

\paragraph{Deletion in degree eight.}
Let $C=C(\Delta^2)$. We first realize the two cup equivalences $Cj\simeq j[8]\{24\}$ for $j=U,V$ by a single map of tangle complexes.

\begin{lemma}\label{lem:delete}
There is a degree-preserving map of tangle complexes
\[
 \delta:C\longrightarrow I[8]\{24\}
\]
such that $\delta j$ is a homotopy equivalence for each of $j=U,V$.
\end{lemma}
\begin{proof}
Apply Proposition~\ref{pr:finite-trace} with $(d,p,h)=(2,0,8)$, so $h-1=7>6$. By Section~\ref{sec:endpoint}, the cup action of $C$ gives the identity bimodule with shifts $(8,24)$. Hence we have
\[
 \Kh^{8,20}(\widehat{\Delta^2};\ZZ)
   \cong \HH_0(H,H)_4 \cong\ZZ .
\]
In internal degree four, the commutator quotient identifies the two copies of $xc^2$ at $U,V$ by the commutator of $xc$ with the opposite saddle. Each represents a generator by \eqref{eq:even-trace} at $s=0$. Fix cup equivalences $Cj\simeq j[8]\{24\}$. Choose a degree-eight cycle $z_j\in\operatorname{Hom}(j,Cj)$ representing the doubly dotted identity under this equivalence.

Filter the trace complex by Hochschild length. Taking braid cohomology first leaves only the row $i=8$, so on this page total degree $i-\ell=8$ forces $\ell=0$. The only possible incoming differential is the Hochschild boundary from length one. Thus the map from braid cohomology in length zero to trace cohomology is the projection to the commutator quotient. The trace of $z_j$ therefore generates the displayed group.

The degree-eight cycles split off the chain group because the quotient is the free image of the differential. Extend the functional dual to the trace of $z_U$ to the chain group in bidegree $(8,20)$. It vanishes on boundaries and takes the trace of $z_V$ to $\pm1$.

For a crossingless four-to-four diagram $W$, bending the four arcs of $I$ gives a natural pairing
\[
 \operatorname{Hom}(W,I)\cong
 \mathcal F(\widehat W)^*\{-4\}.
\]
Closing a cobordism $W\to I$ and capping the four circles of $\widehat I$ raises degree by four. The Frobenius pairing in the disk basis $1,X$ has matrix $\left(\begin{smallmatrix}0&1\\1&0\end{smallmatrix}\right)$, so the pairing is unimodular. Bending commutes with precomposition. Hence the functional of degree $-20$ defines a degree $-24$ map $C^8\to I$, and vanishing on boundaries is the chain map condition.

Under the cup equivalences, $\delta j$ represents $n_j\id_j$ for $n_j\in\ZZ$, since $\operatorname{End}^0(j)=\ZZ\id_j$. By naturality, the functional on the trace of $z_j$ equals $n_j$ times the capped trace of the doubly dotted identity, up to sign. Each saddle sends $X$ to $X\otimes X$ and each cap sends $X$ to $1$. Hence we have $n_j=\pm1$.
\end{proof}

\paragraph{Deletion in degree six.}\label{sec:rho}

By Lemma~\ref{lem:even-evaluation}, the evaluation of $\eta_1$ generates the group in bidegree $(6,16)$. Extend its dual functional from cycles and bend as in Lemma~\ref{lem:delete}. Extending by zero off degree six gives
\begin{equation}\label{eq:rho}
 \rho\colon C\longrightarrow I[6]\{20\},\quad C=C(\Delta^2).
\end{equation}
The quantum shift is $16+4=20$. On closure, $\rho$ sends the evaluation of $\eta_1$ to the lowest unlink generator $X^{\otimes4}$, on which the four caps take value one.

For $s\ge1$, we insert $\rho$ into the indicated full twist in
\[
 \Delta^{2s+1}=\Delta\,\underbrace{\Delta^2}_{\rho}\,\Delta^{2s-2}.
\]
Write $R_s$ for the induced map on closures, of bidegree $(-6,-20)$ after removing shifts.

\begin{lemma}\label{lem:two-ops}
Suppose a derived morphism from $B_\tau$ to a shift of itself in the coefficient variable induces a Hochschild homology map of bidegree $(-2,-4)$. For $m\ge2$ in even degree and $m\ge1$ in odd degree, write
\[
 \xi_m\longmapsto a_m\xi_{m-1},\quad
 ZW^{[m]}\longmapsto b_m ZW^{[m-1]} .
\]
Then we have $|a_m|=|b_n|$ for every $m\ge2$ and $n\ge1$.
\end{lemma}
\begin{proof}
Put $R=B\otimes_\ZZ B^{\mathrm{op}}$. On the right $R$-module $B_\tau$, $z_L$ acts by $\tau(z)$ and $z_R$ by $z$. Interchanging the left variables is an automorphism of $R$ and converts the product resolution of Section~\ref{sec:corner-hh} into a resolution $P'$ of $B_\tau$ with
\[
 dE_x=y_L-x_R,\quad dE_y=x_L-y_R,\quad
 dU_x=(y_L+x_R)E_x,\quad dU_y=(x_L+y_R)E_y .
\]
A cochain $f$ in $\operatorname{Hom}_R(P',B_\tau)$ of bidegree $(2,-4)$ takes integer values on $U_x,U_y,E_xE_y$. The cocycle equation on $U_xE_y$ gives $2x f(E_xE_y)=0$.
Here $f(E_xE_y)$ lies in the degree-zero summand $\ZZ\cdot 1$, and $x$ has infinite additive order. It follows that $f(E_xE_y)=0$. The two lowering maps $D_x,D_y$ lift the remaining coordinate cochains. Thus $f$ lifts to the chain map $a_xD_x+a_yD_y$ with $a_z=f(U_z)$.

Tensoring $P'$ over $R$ with the diagonal $B$ gives the twisted trace differential of Lemma~\ref{lem:corner-hh}. On $\xi_m$ and $ZW^{[m]}$, both $D_x$ and $D_y$ lower $m$ by one. Thus the multiplier in either parity is $a_x+a_y$. Passing to a resolution of the diagonal changes the generators of the infinite cyclic groups by at most a sign.
\end{proof}

\begin{proposition}\label{pr:rho-action}
In the $B$-corner, the map inducing $R_s$ sends each $\xi_m$ for $m\ge2$ to $\pm2\xi_{m-1}$ and each $ZW^{[m]}$ for $m\ge1$ to $\pm2ZW^{[m-1]}$.
\end{proposition}
\begin{proof}
The two odd braid complexes have sole cohomology bimodule $H_\tau$ with shifts differing by $(8,24)$. Subtracting the deletion shifts $(6,20)$ gives the drop $(2,4)$ in Hochschild length and internal degree. The exact restriction $e(-)e$ therefore yields a morphism as in Lemma~\ref{lem:two-ops}.

Before restriction, the map is $M(\Delta\rho)\otimes_H M(\Delta^{2s-2})$. As in \eqref{eq:fixed-proj}, the second factor is the shifted identity bimodule in the derived category, so the morphism is independent of $s$ up to sign. Deletion commutes with inclusion on bar chains and with trace evaluation. Canonical truncations preserve the corner inclusion.

Let $a$ be the coefficient of $\xi_2$ in the image of $\xi_3$ for $s=1$. On $\Delta\,\Delta^2$, $\pi$ and $\rho$ act on distinct factors, giving the commutative square on closures
\[
\begin{array}{ccc}
 \Kh^{6,22}(\widehat{\Delta^3})
    &\xrightarrow{\ \pi\ }& \Kh^{6,16}(\widehat{\Delta^2})\\
 \big\downarrow\!{\scriptstyle R_1} && \big\downarrow\!{\scriptstyle \rho}\\
 \Kh^{0,2}(\widehat\Delta)
    &\xrightarrow{\ \pi\ }& \Kh^{0,-4}(\widehat I)
\end{array}
\]
Applying $\pi$ first sends the corner class to $\pm2\eta_1$ by \eqref{eq:even-corner} and \eqref{eq:even-trace}. Evaluation followed by $\rho$ gives $\pm2X^{\otimes4}$. The other composite gives $\pm aX^{\otimes4}$ by Lemma~\ref{lem:base-proj}. The two values lie in $\Kh^{0,-4}(\widehat I)=\ZZ X^{\otimes4}$. Comparing them gives $|a|=2$. Lemma~\ref{lem:two-ops} gives the same absolute value in both parities.
\end{proof}

\subsection{Direct summands in even and odd degrees}\label{sec:second}

A class $w\in G$ is primitive if some $\lambda:G\to\ZZ$ satisfies $\lambda(w)=1$. Let $w_{0,0}\in\Kh^{0,2}(\widehat\Delta)$ be the evaluation of the corner image of $\xi_2$. Lemma~\ref{lem:base-proj} identifies its projection with a generator, so $w_{0,0}$ is primitive.

\begin{lemma}\label{lem:prim-even}
The class $w_{s,s}$ in Proposition~\ref{pr:all-divisibility} is primitive for every $s\ge1$.
\end{lemma}
\begin{proof}
Apply Proposition~\ref{pr:rho-action} to $\xi_{s+2}$. Naturality gives
\[
 2^s R_s(w_{s,s})=\pm 2\cdot2^{s-1}w_{s-1,s-1}
\]
in the smaller torus link. By induction, choose $\lambda$ with $\lambda(w_{s-1,s-1})=1$. Applying $\lambda$ and cancelling $2^s$ in $\ZZ$ gives $(\lambda R_s)(w_{s,s})=\pm1$. Thus $\pm\lambda R_s$ witnesses primitivity even if the torus-link groups have torsion.
\end{proof}

\begin{corollary}\label{cor:delete}
For $s\ge r\ge1$, the group $\Kh^{8s-2r,20s-1-4r}(B_s;\ZZ)$ has a cyclic direct summand of order $2^r$.
\end{corollary}
\begin{proof}
Put $h=8s-2r$ and $Q=24s+2-4r$. Deleting the leftmost $s-r$ full twists of $\Delta^{2s+1}$ by Lemma~\ref{lem:delete} induces
\[
 \Kh^{h,Q}(T(4,4s+2);\ZZ)
 \longrightarrow
 \Kh^{6r,20r+2}(T(4,4r+2);\ZZ).
\]
Since $\Delta^{2r+1}j$ is homotopy equivalent to a shifted cup, deletion induces an isomorphism on each cup and hence on the sole cohomology bimodule. After shifting, this is a graded automorphism of $H_\tau$, thus multiplication by a central unit of degree zero, necessarily $\pm1$. Functoriality of the derived trace gives the same action on trace homology.

Naturality of evaluation sends $w_{s,r}$ to $\pm w_{r,r}$. Pulling back a functional from Lemma~\ref{lem:prim-even} proves $w_{s,r}$ primitive. Quotienting by $2^rw_{s,r}$ in Proposition~\ref{pr:all-divisibility} yields the summand.
\end{proof}

\begin{corollary}\label{cor:delete-red}
For $s\ge r\ge1$, the reduced group $\widetilde{\Kh}^{8s-2r,20s-4r}(B_s;\ZZ)$ also has a cyclic direct summand of order $2^r$.
\end{corollary}
\begin{proof}
For $E\Delta^{2s+1}$, the marked trace has coefficients $xHe\otimes_A eH_\tau$ up to shifts. Since $eH_\tau$ is left $A$-free and right $H$-projective, cyclicity gives the trace over $A$ of $eH_\tau\otimes_H xHe\cong yB_\tau$ via $z\otimes u\mapsto z\tau(u)$. This bimodule is free on $y$ as a left $A$-module, with zero right $x$-action. Under our right $A^e$-module convention, $x_L$ therefore acts by zero and $x_R$ by left multiplication by $x$. In the trace of the periodic resolution we obtain $d_{2k+1}=-x$ and $d_{2k+2}=x$ for $k\ge0$. Since $\ker(x)=\im(x)=\ZZ xy$, only length zero survives, with generator $[y]\in yB/xyB$.

The inclusion into the unmarked trace sends $[y]$ to $[x]$ in $B/(x-y)$. By Lemma~\ref{lem:all-turnback}, evaluation sends $[x]$ to the lower unknot generator up to sign. The inclusion of the marked closure identifies its homology with this same summand. By naturality, marked evaluation is a quasi-isomorphism in all degrees, with the fourth output marked and quantum shift $\{1\}$.

Set $n=2r+4$, $t=2n+2$, $h=8s-2r$, $Q=24s+2-4r$. After removal of the cone shift, column $j$ of the marked quotient has homology only in length zero and internal degree $2j+2$. Thus $j=n$ is the unique contributing column, with the same generator as in the untruncated complex. By \eqref{eq:marked-corner}, its connecting image is the marked evaluation of the corner image of $\xi_{r+2}$.

Set $m=r+2$. At each initial vertex, $x,xc,xc^2$ form a basis of the marked coefficient group. Every coefficient of the image cycle $2^{m-2}z_m$ in \eqref{eq:corner-image} is an integral combination of these basis elements.
The expansion of $D^{[j]}$ shows that each coordinate is divisible by $2^{m-2}=2^r$. Dividing in the marked chain group gives a cycle whose inclusion is exactly $z_m$ before evaluation. Both full-twist deletions commute with the inclusion since they act away from the marked boundary. By naturality, evaluating the divided marked cycle gives
\[
 \widetilde w_{s,r}\in
 \widetilde{\Kh}^{h,Q+1}(T(4,4s+2);\ZZ)
\]
whose image under marked inclusion is $\pm w_{s,r}$. Composing this inclusion with a functional taking $w_{s,r}$ to one, as in Corollary~\ref{cor:delete}, proves that $\widetilde w_{s,r}$ is primitive. The quotient by $2^r\widetilde w_{s,r}$ therefore contains $\ZZ/2^r$ as a direct summand.
\end{proof}

In odd degree, two adjacent columns contribute to the turnback quotient, so we must check that the cokernel of the connecting map splits off.

For $s\ge r\ge1$, we write $n=2r+3$, $t=2n$, $d=2s+1$, $H'=8s+1-2r$ and $Q'=24s+6-4r$. Put
\[
 G_{s,r}=\Kh^{H',Q'}(\widehat{\Delta^{2s+1}}),\quad
 \zeta_r=ZW^{[r+1]}\in\HH_n(B,B_\tau)_t.
\]
Let $v_{s,r}\in G_{s,r}$ be the evaluation of $-2K-2L-M$ in Proposition~\ref{pr:odd-corner} for $m=r+1$. The corner image of $\zeta_r$ evaluates to $2^rv_{s,r}$.

\begin{lemma}\label{lem:odd-split}
For $p>2r+3$, there is a split injection
\[
 G_{s,r}/\langle 2^r v_{s,r}\rangle
   \longrightarrow \Kh^{H',Q'-p}(L_{2s+1,p}).
\]
\end{lemma}
\begin{proof}
In the quotient of Proposition~\ref{pr:all-divisibility}, internal degree $2n$ selects the unit in column $n$ and the dot in column $n-1$. Both columns occur since $p>n$. Their differential vanishes since $n$ is odd. The first generator maps to $\pm2^rv_{s,r}$ under the connecting map. Write $T=\widehat{\Delta^{2s+1}}$ and denote the connecting map out of the second copy of $\ZZ$ by $\partial'$.
The long exact sequence gives
\[
 0\longrightarrow G_{s,r}/\langle 2^r v_{s,r}\rangle
 \longrightarrow \Kh^{H',Q'-p}(L_{2s+1,p})
 \longrightarrow \ker\!\left(\ZZ\xrightarrow{\partial'}\Kh^{H'+1,Q'}(T)\right)
 \longrightarrow 0 .
\]
The kernel is a subgroup of $\ZZ$, hence free. The sequence therefore splits.
\end{proof}

\begin{lemma}\label{lem:odd-base}
There is a homomorphism $G_{1,1}\to\ZZ$ taking $v_{1,1}$ to one.
\end{lemma}
\begin{proof}
For $L_{3,6}=\widehat{P^3}$, the two entries in \cite[Table~9]{MPS} give
\[
 \Kh^{6,20}(L_{3,6})=0,\quad
 \Kh^{7,20}(L_{3,6})\cong(\ZZ/2)^2 .
\]
For $p=6$, columns $5$ and $4$ in the proof of Lemma~\ref{lem:odd-split} contribute two copies of $\ZZ$ to the long exact sequence. The first is preceded by $\Kh^{6,20}(L_{3,6})=0$. The map from $\Kh^{7,20}(L_{3,6})$ to the second is zero since its source is finite. Hence we have a short exact sequence
\[
 0\longrightarrow\ZZ\xrightarrow{\,1\mapsto\pm2v_{1,1}\,}
 G_{1,1}\longrightarrow(\ZZ/2)^2\longrightarrow0 .
\]
Thus $2v_{1,1}$ has infinite order and $G_{1,1}$ has rank one. If $a$ is the free coordinate of $v_{1,1}$, projection onto the free quotient induces a surjection $(\ZZ/2)^2\to\ZZ/(2a)$. Since $2$ annihilates the source, we have $a=\pm1$.

The signed cube of $P^3$ independently gives the following chain ranks at quantum degree $20$. The last two columns give all nonzero Smith factors of the outgoing map by multiplicity.
\[
\begin{array}{c|r|rr}
 i&\operatorname{rank} C^i&1&2\\ \hline
 5&1272&1014&0\\
 6&2805&1789&2\\
 7&3426&1635&0
\end{array}
\]
Here we have $\operatorname{rank} C^8=2496$. The equalities $2805=1014+1789+2$ and $3426=1789+2+1635$ give zero free rank in degrees six and seven. Since $\im d^i$ is free, we have $\operatorname{Tor}_{\ZZ}H^i=\operatorname{Tor}_{\ZZ}(\coker d^{i-1})$, where $\operatorname{Tor}_{\ZZ}$ denotes the torsion subgroup. For a state with $i$ ones and $c$ circles, label $(c+i+12-20)/2$ circles by $X$. Each edge applies multiplication or comultiplication on the affected circles with sign $(-1)^{\#\text{ preceding ones}}$. After unit elimination, only $d^6$ has a nonzero residual matrix. Dividing it by two gives two unit pivots and zero elsewhere. The script \texttt{check\_base.py} reproduces the calculation.
\end{proof}

\begin{theorem}\label{th:all-odd}
If $1\le r\le s$ and $p>2r+3$, then the group
\[
 \Kh^{8s+1-2r,\,24s+6-4r-p}(L_{2s+1,p})
\]
contains $\ZZ/2^r$ as a direct summand.
\end{theorem}
\begin{proof}
For $r=s\ge2$, we apply Proposition~\ref{pr:rho-action} to $\zeta_s$ and evaluate to obtain
\[
 2^sR_s(v_{s,s})=\pm2^s v_{s-1,s-1}.
\]
Starting with Lemma~\ref{lem:odd-base}, choose $\lambda_{s-1}:G_{s-1,s-1}\to\ZZ$ with $\lambda_{s-1}(v_{s-1,s-1})=1$. Cancelling $2^s$ after applying $\lambda_{s-1}$ gives $(\lambda_{s-1}R_s)(v_{s,s})=\pm1$.

For $s>r$, we delete $s-r$ full twists by Lemma~\ref{lem:delete}. As in Corollary~\ref{cor:delete}, the induced trace map is $\pm\id$ after shifting, so $v_{s,r}$ maps to $\pm v_{r,r}$ and is primitive. Lemma~\ref{lem:odd-split} now gives the summand.
\end{proof}

\begin{corollary}\label{cor:all-red-odd}
For $1\le r\le s$, the group $\red^{8s+3-2r,20s+6-4r}(B_s)$ contains a direct summand $\ZZ/2^r$.
\end{corollary}
\begin{proof}
Allow $0\le r\le s$ and put $n=2r+1$, $t=4r+4$, $p=4s+3$. In the marked quotient of Corollary~\ref{cor:delete-red}, only $j=n$ contributes in internal degree $t$. Hence the reduced knot group is the cokernel of the evaluated marked corner map with source $\ZZ$ generated by $xZW^{[r]}$ and target
\[
 \widetilde G_{s,r}
   =\red^{8s+3-2r,24s+9-4r}(\widehat{\Delta^{2s+1}}).
\]
For $r\ge1$, the generator maps to $2^r\widetilde v_{s,r}$, where $\widetilde v_{s,r}$ is the evaluation of $-K'+a_3$ from the proof of Theorem~\ref{thm:reduced}.

For $s=r=0$, the destabilizations in Lemma~\ref{lem:base-proj} with $1^{-1}$ replacing $1^{-3}$ reduce $L_{1,3}=\widehat{P\sigma_1^{-1}}$ to the closure of $21$, the unknot. To compute $\widetilde G_{0,0}=\red^{3,9}(T(2,4))$, dualize the negative two-strand twist model of Section~\ref{sec:two-strand}. The identity has shift $4$ and the turnback in degree $1\le j\le4$ has shift $3+2j$. Each turnback closes to one circle, so reduced quantum degree nine contains a single generator in degree three. Since the cokernel vanishes, the evaluation $\widetilde v_{0,0}$ of $xZ$ generates this copy of $\ZZ$.

Write $M_j=M(\Delta^{2j+1})$. For $s\ge1$, the map $f_s$ induced by $\rho$ commutes with the output dot, giving the commutative square
\[
\begin{array}{ccc}
 M_s &\xrightarrow{\ f_s\ }& M_{s-1}[6]\{20\}\\
 \big\downarrow{\scriptstyle x}&&\big\downarrow{\scriptstyle x}\\
 xM_s &\xrightarrow{\ f_s|_{xM_s}\ }& xM_{s-1}[6]\{20\}.
\end{array}
\]
On the corner, the separate truncations of Section~\ref{sec:reduced} identify the vertical maps with $\mu_x\colon B_\tau\to xB_\tau$, $z\mapsto xz$.
The horizontal maps are derived morphisms between rows with relative shift $(8,24)-(6,20)=(2,4)$. Thus the ordinary and marked trace maps $\rho_*,\rho_*^x$ lower bidegree by $(2,4)$. By Proposition~\ref{pr:rho-action},
\[
 \rho_*^x\bigl(xZW^{[s]}\bigr)
   =(\mu_x)_*\rho_*\bigl(ZW^{[s]}\bigr)
   =\pm2xZW^{[s-1]} .
\]
Evaluation gives $2^sR_s(\widetilde v_{s,s})=\pm2^s\widetilde v_{s-1,s-1}$. Composing with an integral functional and cancelling in $\ZZ$ proves primitivity by induction.

For $s>r$, deletion by $\delta$ in Lemma~\ref{lem:delete} acts after shifting by $\pm\id$ on $H_\tau$ as in Corollary~\ref{cor:delete}. The inclusion of the marked cohomology row identifies it with $xH_\tau\subset H_\tau$, so deletion acts by the same sign on this row. Deleting $s-r$ full twists therefore sends $\widetilde v_{s,r}$ to $\pm\widetilde v_{r,r}$. The cokernel contains the claimed summand.
\end{proof}

\section{The endpoint group of four-strand torus links}
\label{sec:kel}
\begin{theorem}\label{th:corner}
Let $s\ge1$, $n\ge4s$ and $Q=3n+8s-4$. In the usual positive braid orientation, we have
\[
 \Kh^{6s,Q}(T(4,n);\ZZ)\cong
 \red^{6s,Q+1}(T(4,n);\ZZ)\cong\ZZ.
\]
The marked inclusion induces this isomorphism, and $\red^{6s-1,Q-1}(T(4,n))=\red^{6s,Q-1}(T(4,n))=0$.
\end{theorem}

Close the Morse complex of the negative braid from \cite[Proposition 3.6 and Lemma 5.1]{Kel} and dualize over $\ZZ$ at chain level. We compute a unimodular minor of the differential into bidegree $(6s,Q)$ and use primitivity of $w_{s,s}$ to determine the remaining cyclic group.

\subsection{Morse cells in three adjacent degrees}
Read the layers from bottom to top with indices $1,2,3,1,2,3,\ldots$ as in \cite[Section 2.3]{Kel}. The letters $1,0$ denote the identity and the Temperley--Lieb turnback, respectively. In an unmatched word, every internal circle has the blue label of quantum degree $-1$ \cite[Lemma 3.5]{Kel}, so the word determines the cell. Let $i$ count zeros, $m$ internal circles and $c$ circles obtained by closing the remaining matching. In the positive dual, the cell has homological degree $i$ and minimum quantum degree
\[
 q_{\min}=3n+i+m-c .
\]
The minimum has multiplicity one. For reduced homology, place the mark on a closing arc. The Morse equivalence, its homotopy inverse and the homotopies are defined before closure, so after closure they commute with the dot on this arc. Since multiplication by $X$ is self-adjoint for the Frobenius pairing, the dual maps and homotopies restrict to the image of the dot. At the minimum all closing circles already carry $X$, so the reduced shift $\{1\}$ raises the minimum to $q_{\min}+1$.

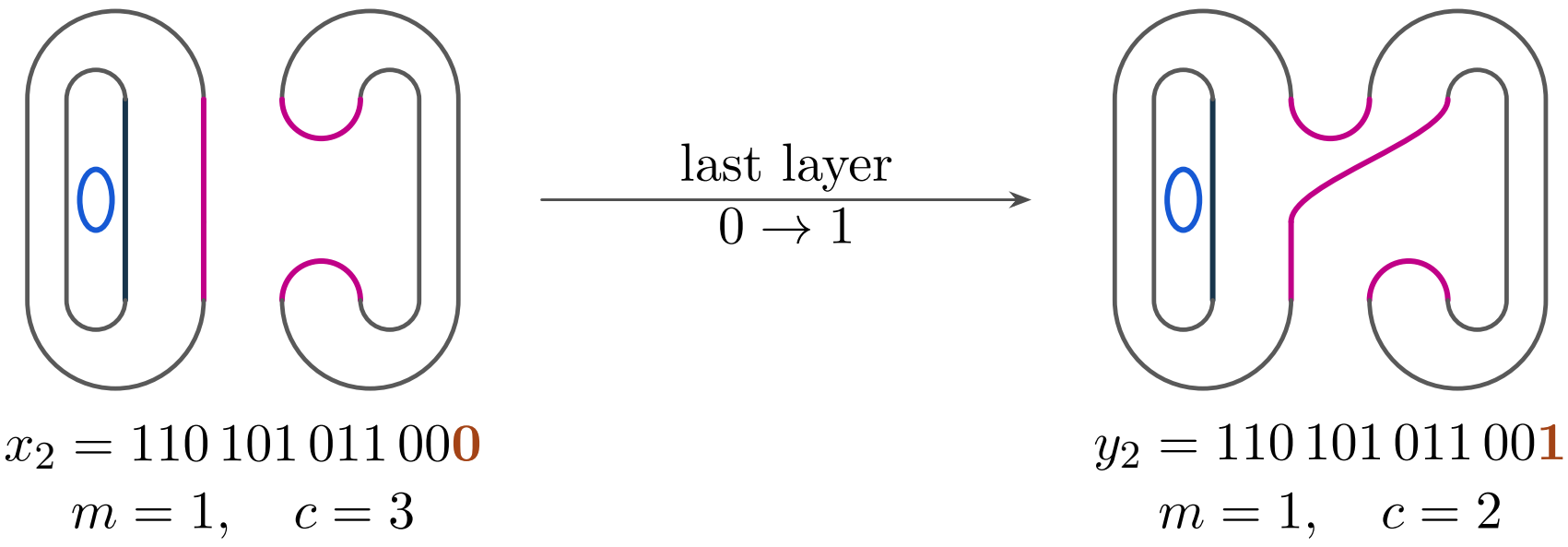
\begin{figure}[htbp]
\centering
\begin{tikzpicture}[ut diagram]
  \foreach \offset/\last in {0/0,222/1}{
    \begin{scope}[shift={(\offset,0)}]
      \draw (0,0) -- (0,41);
      \draw[utBlue] (16,0) -- (16,16)
        (32,0) arc[start angle=180,end angle=0,radius=8];
      \draw[utInternal] (-6,20.5) ellipse[x radius=3.3pt,y radius=6.2pt];
      \draw[black!65,line width=.9pt] (0,41) arc[start angle=0,end angle=180,radius=6]
        -- ++(0,-41) arc[start angle=180,end angle=360,radius=6]
        (16,41) arc[start angle=0,end angle=180,radius=18]
        -- ++(0,-41) arc[start angle=180,end angle=360,radius=18]
        (32,41) arc[start angle=180,end angle=0,radius=18]
        -- ++(0,-41) arc[start angle=0,end angle=-180,radius=18]
        (48,41) arc[start angle=180,end angle=0,radius=6]
        -- ++(0,-41) arc[start angle=0,end angle=-180,radius=6];
      \ifnum\last=0
        \draw[utBlue] (16,16) -- (16,41)
          (32,41) arc[start angle=180,end angle=360,radius=8];
      \else
        \draw[utBlue] (16,16) .. controls +(0,8) and +(0,-8) .. (48,41)
          (16,41) arc[start angle=180,end angle=360,radius=8];
      \fi
    \end{scope}
  }
  \draw[ut guide,-{Stealth[length=4.6pt]}] (85,20.5)
      -- node[above] {last layer} node[below] {$0\to 1$} (185,20.5);
  \node at (24,-30) {$x_2=110\,101\,011\,00{\color{utAccent}\mathbf{0}}$};
  \node at (246,-30) {$y_2=110\,101\,011\,00{\color{utAccent}\mathbf{1}}$};
  \node at (24,-44) {$m=1,\quad c=3$};
  \node at (246,-44) {$m=1,\quad c=2$};
\end{tikzpicture}
\caption{The edge $x_2\to y_2$ for $s=1$ and $n=4$ in the negative complex, after planar isotopy. The saddle merges two circles meeting the gray closing arcs. The small internal circle keeps its blue label of degree $-1$.}
\label{fig:morse-edge}
\end{figure}

Set $A=111$, $B=101011000110$, $C=010001$. Removing the common prefix $A^{n-4s}$ gives the following list of cells with $i=6s$ and $q_{\min}\le Q$.
\[
\begin{array}{c|lll|c|c}
 &\multicolumn{3}{c|}{\text{word}}&m&c\\ \hline
 x_1&100&B^{s-1}&101011001&2s-1&3\\
 x_2&110&B^{s-1}&101011000&2s-1&3\\
 x_3&000110&B^{s-1}&101011&2s-1&3
\end{array}
\]
All three have $q_{\min}=Q$. No cell in degree $6s+1$ satisfies $q_{\min}\le Q$. In degree $6s-1$, every such cell has $q_{\min}=Q$ and prefix $A^{n-4s}$. We use the two suffixes
\[
 y_1=100\,B^{s-1}\,101011011,\quad
 y_2=110\,B^{s-1}\,101011001.
\]
Each has $m=2s-1$ and $c=2$. For $s=1$ and $n=4$, Figure~\ref{fig:morse-edge} shows why $c$ drops by one along $x_2\to y_2$.

For the enumeration, let $e$ be the empty word and set
\[
\begin{aligned}
 E_1&=\{000,001,010,011\},&
 E_2&=\{e,100,110,000110\},\\
 E_3&=\{100001,110001,000110001\},&
 E_6&=\{e,010\},\\
 E_5&=\{101010001,101011000110001\},\quad&
 E_4&=\{e,101,101010\}\cup101011(\{e\}\cup E_1).
\end{aligned}
\]
In the notation of \cite[Lemma 5.1, equation (22)]{Kel}, the unmatched words are $A^a w$, $a\ge0$, of length $3n$, where
\[
 w\in E_1\ \cup\ E_2 B^k E_4\ \cup\ E_2 B^k E_5 C^l E_6
       \ \cup\ E_3 C^l E_6,\quad k,l\ge0.
\]
Start with four vertical arcs. At a zero of index $j$, pair the ends $j,j+1$ and join their former partners. If the ends were paired, count one internal circle instead. Close each final position to its initial end to compute $c$.

It suffices to enumerate $k=0,1$ and $l=0,1,2$. For $u\in E_2$, $uB$ and $uBB$ have the same matching and differ by two internal circles. Every $B$ after the first adds $(6,2,0)$ to $(i,m,c)$. Before $C^l$, the ends have pairing $(14)(23)$, which $C$ preserves while adding $(4,2,0)$. For $h=i-6s\in\{-1,0,1\}$, we retain $i\equiv h\pmod6$ and compute
\[
 s_0=(i-h)/6,\quad f=i+m-c+4-8s_0,\quad
 b=4s_0-|w|/3 .
\]
Here $f=q_{\min}-Q$ and $b$ is the required exponent of the prefix $A$ at $n=4s_0$. Each $B$ after the first raises $s_0$ by one and preserves $f,b$. Three additional copies of $C$ raise both $s_0$ and $f$ by two, so it suffices to test the three residues of $l$.

\begin{samepage}
For $k=0,1$ and $l=0,1,2$ there are $182$ representative suffixes, of which $89$ satisfy the congruence for some $h\in\{-1,0,1\}$. None of these $89$ has $f<0$. For $s_0\le0$ only the empty suffix has $f=0$, with $k=s_0=0$. The table counts all representatives with $f=0$ and $s_0\ge1$ before further copies of $B$ are inserted. We put $k=0$ for words without a $B$-block.
\[
\begin{array}{rrr|rrr}
 h&s_0&k&b=0&b=1&b=2\\ \hline
 -1&1&0&3&5&0\\
 -1&2&0&0&1&2\\
 -1&2&1&3&4&0\\
 -1&3&1&0&1&2\\ \hline
  0&1&0&3&0&0\\
  0&2&1&3&0&0
\end{array}
\]
\end{samepage}
At fixed $s$, a representative with $k=0$ contributes only for $s=s_0$. Each representative with $k=1$ contributes once for each $s\ge s_0$ by inserting $s-s_0$ more copies of $B$. The prefix is then $A^{n-4s+b}$. Thus the two rows with $h=0$ give the three cells $x_1,x_2,x_3$ for $s=1$ and $s\ge2$, respectively. For $h=-1$ the counts are $3+5=8$ at $s=1$, $3+7=10$ at $s=2$ and $7+3=10$ at $s\ge3$. No row has $h=1$. Hence for $n\ge4s$ the cell counts at $Q$ in degrees $6s-1,6s,6s+1$ are $(8,3,0)$ for $s=1$ and $(10,3,0)$ for $s\ge2$. The script \texttt{check\_corner.py} checks the periodic increments and the counts summed over $s_0,k$.

\subsection{The Morse differential and the endpoint group}

We use the greedy matching in \cite[Algorithm~2]{Kel}.
For an isomorphism edge $a\to b$, let $\mathcal L$ consist of the red circles merged in $a$ and the blue circles split off in $b$.
Its stage is $u=\min_{\ell\in\mathcal L}\max(\ell)$, where $\max(\ell)$ denotes the last layer met by $\ell$.
Process the stages in increasing order. At stage $u$, process the crossing indices in the order $u,u-1,\ldots,1$, matching only pairs whose two ends are still available. In the negative complex, a forward edge changes $0$ to $1$. A differential path between unmatched cells starts and ends with a forward edge. It alternates forward and reversed matched edges because two reversed edges cannot be consecutive and the net degree change is one.

Suppose $u0,u1$ are unmatched words of length $k$ and the last zero of $u0$ creates no circle. We claim that any differential path ending at $u1$ that changes the last letter consists of the direct edge $u0\to u1$. Let $z0\to z1$ be the last such change. The saddle preserves the labels of all circles completed before layer $k$, which we include in $z$. If the path continues, it reverses a matched edge ending at $z1$. Both ends of this edge have final letter $1$. The last layer consists of straight strands, so no internal circle has its highest point there. The matching stage is therefore at most $k-1$. Since $z0$ and $z1$ agree on the first $k-1$ labelled layers, it follows from \cite[Lemma~3.2, equation~(7)]{Kel} that $z0$ is also a matched target at a stage at most $k-1$. This contradicts the fact that $z0$ is either unmatched or a matched source. Hence $z1=u1$. As the last zero creates no circle, the unique predecessor is $u0$, which is unmatched and must start the path.

Hence the only path $x_2\to y_2$ is the direct edge. Both $x_1,y_1$ end in $1$. Changing the last letter of $y_1$ to $0$ gives
\[
 A^{n-4s}\,100\,B^{s-1}\,101011010.
\]
This word is unmatched by the list for $E_4$, and its final zero creates no circle. Thus a path $x_1\to y_1$ cannot change the final letter. Appending a final $1$ creates no internal circle. By \cite[Lemma~3.2 and its proof]{Kel}, the matches through stage $k-1$ for words of length $k$ ending in $1$ are exactly the extensions of the matches on their prefixes. No edge between two such words can be matched at stage $k$, since a circle realizing that stage would meet the last layer.
Deleting the final $1$ therefore preserves the directed path and its unmatched endpoints. The shortened endpoints differ only in the last letter, with no new circle, so only the direct edge occurs.

By the proof of \cite[Lemma~6.1]{Kel}, words beginning with $1$ are closed under directed paths, and deleting this $1$ identifies the induced graph with that of the shorter braid. Iteration shows that a path cannot shorten the initial run of ones. Since this run is longer in $x_2$ than in $y_1$, the entry $x_2\to y_1$ is zero. Both diagonal edges preserve the internal circles and merge two closing circles. On highest labels, their coefficients are $\pm1$ by $1\cdot1=1$. With rows $y_1,y_2$ and columns $x_1,x_2$ the minor is
$\left(\begin{smallmatrix}\pm1&0\\ *&\pm1\end{smallmatrix}\right)$,
of determinant $\pm1$. In the positive dual, the two relations eliminate $x_1^*,x_2^*$, and there are no outgoing terms. Thus $x_3^*$ generates the group.

\begin{proof}[Conclusion of the proof of Theorem~\ref{th:corner}]
For $n\ge4s$, prefixing $A^{n-4s}$ identifies the cells at quantum degree $Q$ in degrees $6s-1,6s,6s+1$ with those at $n=4s$, since every surviving suffix has $b\ge0$. Applying \cite[Lemma~6.1]{Kel} to each prefixed letter preserves the differential up to a common sign, also after closure. For $n=4s+2$, the cyclic group contains the primitive class $w_{s,s}$ by Lemma~\ref{lem:prim-even}. It is therefore infinite cyclic for every $n\ge4s$. The minimum-degree calculation gives zero reduced chain groups at $(6s-1,Q-1)$ and $(6s,Q-1)$. The marked exact sequence gives the isomorphism.
\end{proof}

\begin{proof}[Proof of Theorem~\ref{th:all}]
Corollaries~\ref{cor:delete} and~\ref{cor:delete-red} give the two summands. For $r=s$, Theorem~\ref{th:corner} and Lemma~\ref{lem:prim-even} give $\Kh^{6s,20s+2}(T(4,4s+2))=\ZZ w_{s,s}$. Proposition~\ref{pr:all-divisibility} now gives $\Kh^{6s,16s-1}(B_s)\cong\ZZ/2^s$.

The quotient by the marked subcomplex is the reduced complex shifted up by one in quantum degree. Thus the groups adjacent to the marked inclusion are $\red^{i,16s-2}(B_s)$ for $i=6s-1,6s$. Restoring the shift $\{4s+3\}$ gives quantum degree $20s+1$. The identity column vanishes there in both degrees by Theorem~\ref{th:corner} with $n=4s+2$. By Lemma~\ref{lem:all-turnback}, turnback column $j\ge1$ contributes one reduced unknot class in $(N-j,3N+1-2j)$ for $N=8s+4$. The two possible columns $j=2s+4,2s+5$ have quantum degrees $20s+5,20s+3$, respectively. Both adjacent groups vanish by the finite twist filtration, so marked inclusion is an isomorphism.
\end{proof}

\section{Applications}\label{sec:applications}

\begin{corollary}\label{cor:flat}
Let $F_s=\widehat{P^{2s+1}}$ be the flat two-cable of $T(2,2s+1)$, with the braid orientation. For every $1\le r\le s$, there is a direct summand $\ZZ/2^r$ in
\[
 \Kh^{8s+1-2r,\,20s+4-4r}(F_s).
\]
If $s\ge2$, there is also such a summand in
\[
 \Kh^{8s-2r,\,20s-4r}(F_s).
\]
These are the two assertions of \cite[Conjecture~3.14]{MPS}. For the knots $B_s$, both assertions hold for $s\ge1$ with quantum degrees decreased by one.
\end{corollary}
\begin{proof}
As in Figure~\ref{fig:knot-family}, $P$ crosses two parallel pairs positively. Thus Section~\ref{sec:trace-model} gives $F_s=L_{2s+1,4s+2}$ and $B_s=L_{2s+1,4s+3}$. Both twist lengths satisfy $p>2r+3$, so Theorem~\ref{th:all-odd} gives the first summand. The second requires $p>2r+4$, valid for $B_s$ and for $F_s$ when $s\ge2$. In this range, the proof of Proposition~\ref{pr:all-divisibility} gives the same sequence with final quantum degree $Q-p$. The evaluated corner class is independent of $p$ up to sign. Apply the retraction of Corollary~\ref{cor:delete}.
\end{proof}

\begin{samepage}
\begin{corollary}\label{cor:geometry}
For every $k\ge1$, there are infinitely many hyperbolic knots and infinitely many prime satellite knots whose integral Khovanov homology contains
\[
 \bigoplus_{r=1}^k (\ZZ/2^r)^2
\]
as a direct summand.
\end{corollary}
\end{samepage}
\begin{proof}
Take $s=k+3$ in Theorem~\ref{th:stable}. The $2k$ bidegrees for $1\le r\le k$ are distinct. The constructions in the proofs of \cite[Lemmas~3.1 and~3.2]{CM} give ribbon concordances from $B_s$ to infinitely many knots of each type. By the theorem of Levine and Zemke \cite[Theorem~1]{LZ}, each such concordance induces a split injection on integral Khovanov homology preserving both gradings. Its restriction to the displayed direct summand is again split.
\end{proof}

Finally, let $c(K)$ denote the crossing number of $K$ and set $M(N)=\max_{c(K)\le N}e_2(K)$. For $N\ge13$, we have
\[
 M(N)\ge\left\lfloor\frac{N-5}{8}\right\rfloor .
\]
Indeed, $s=\lfloor(N-5)/8\rfloor$ gives $c(B_s)\le8s+5\le N$ and $e_2(B_s)\ge s$. In each of $\Kh(B_s)$ and $\red(B_s)$, the two families occupy distinct bidegrees. Hence each two-primary subgroup has order at least $\prod_{r=1}^s 2^{2r}=2^{s(s+1)}$.

\begin{remark}
Shumakovitch's conjecture for knots \cite[Conjecture~1]{Sh} asks whether every nontrivial knot has an element of order two in integral Khovanov homology. For $B_s$, Theorem~\ref{th:all} with $r=1$ gives a direct summand $\ZZ/2$. The general case remains open.
\end{remark}

\section*{Acknowledgments}

This work was supported in part by the National Natural Science Foundation of China (NSFC Grant No. 12401080), the Science and Technology Research Program of Chongqing Municipal Education Commission (Grant No. KJQN202601151), the Scientific Research Foundation of Chongqing University of Technology, the National Key Research and Development Program of China (NKPs Grant No. 2024YFA1013201), the Natural Science Foundation of Chongqing (NSFCQ Grant No. CSTB2024NSCQ-LZX0040), and the Special Project of Chongqing Municipal Science and Technology Bureau (Grant No. 2025CCZ015).

\section*{Declaration of AI use}
The authors conceived the original ideas and interpreted all results. AI tools (Codex, ChatGPT, and Astra 6.3) were used to assist in the formulation of methods and proofs.

\setlength{\bibsep}{5pt plus 1pt minus 1pt}
\bibliographystyle{plain}

\end{document}